\documentclass[10pt]{article}

\input{src/project-preamble}

\usepackage[display-counters=section]{declare-style-notes}
\usepackage{declare-maths}
\usepackage{declare-text}
\usepackage[numbering-within=document]{declare-tables-figures}
\usepackage[numbering-within=section]{declare-theorems-notes}
\usepackage{declare-bibliography}

\AddToHook{env/tikzcd/begin}{%
	\robustify\H\robustify\L\robustify\O\robustify\P\robustify\S
	\robustify\AA\robustify\SS\robustify\ae
}

\usetikzlibrary{arrows.meta, decorations.markings}
\definecolor{gcgreen}{RGB}{0, 88, 55}
\definecolor{gcred}{RGB}{175, 32, 45}

\tikzset{
  gc contour/.style={
    color=gcgreen, line width=0.85pt,
    postaction={decorate},
    decoration={
      markings,
      mark=at position 0.53 with
        {\arrow[gcgreen]{Stealth[length=4.3pt, width=3.5pt]}}
    }
  },
  gc puncture/.style={draw=gcred, fill=white, line width=0.85pt}
}

\hypersetup{
	pdfauthor = {Nikita Nikolaev},
	pdftitle = {The First Homology Groupoid},
	pdfsubject = {First homology, integration of closed one-forms, and holomorphic separability},
	pdfkeywords = {first homology groupoid, fundamental groupoid, abelianisation, topological groupoids, Lie groupoids, universal abelian cover, period integrals, Stein spaces},
}

\title{\Large\bfseries The First Homology Groupoid}
\author{Nikita Nikolaev}
\affil{School of Mathematics, University of Edinburgh, United Kingdom}
\date{17 December 2026}

\begin{document}

\maketitle

\begin{abstract}
\noindent
We construct and study the \textit{first homology groupoid} of a topological space.
Its isotropy group at every point is canonically the first homology group of the entire space.
For path-connected spaces, the first homology groupoid is canonically the abelianisation of the fundamental groupoid.
For locally path-connected Hausdorff spaces, we give a necessary and sufficient condition for the existence of a natural covering topology on this groupoid.
With this topology, the source fibre at every point is a disjoint union of copies of the universal abelian cover of the corresponding connected component.

For differentiable manifolds in the $\rm{C}^\infty$, real analytic, or holomorphic category, the first homology groupoid is a Hausdorff Lie groupoid in the same category.
We classify all differentiable additive functions on this groupoid.
Every such function admits a unique decomposition into the integral of a closed one-form and a locally constant additive function which vanishes on all path classes.
In particular, on a connected manifold, every differentiable additive function arises by integration of a unique closed one-form.

We also extend the construction to $\rm{C}^k$-manifolds and reduced complex analytic spaces.
We prove that the first homology groupoid of a reduced Stein space is itself Stein.
For Stein manifolds, we determine precisely when two arrows can be distinguished by integration of closed holomorphic one-forms.
\end{abstract}

{\footnotesize

\textbf{2020 MSC:}
\MSCSubjectCode{22A22} (primary),		
\MSCSubjectCode{58H05},					
\MSCSubjectCode{55N10},					
\MSCSubjectCode{58A10},					
\MSCSubjectCode{32E10}					
}

\vspace{-10pt}
\tableofcontents

\pagebreak
\setcounter{section}{-1}
\section{Introduction}
\label{261212.150022.796}

One of the advantages of the fundamental groupoid $\Pi_1 (\X)$ over the fundamental group $\pi_1 (\X, x_0)$ of a topological space $\X$ is that we do not need to choose a basepoint $x_0$.
On the other hand, the first homology group $\H_1 (\X; \ZZ)$ already makes no reference to a basepoint.
Why, then, should we want a first homology \textit{groupoid}?
One answer is provided by integration of closed one-forms.
On a manifold, the periods of a closed one-form $\omega$ determine it only up to an exact one-form $\d{f}$.
In contrast, its integrals along chains with variable endpoints determine the one-form itself.

In this paper, we construct and study the \dfn{first homology groupoid}
\begin{eqn}
	\rm{H}_1 (\X) \rightrightarrows \X
\end{eqn}
of a topological space $\X$.
An arrow from $x_1$ to $x_2$ in $\rm{H}_1 (\X)$ is a singular $1$-chain $c$ on $\X$ with boundary $\del c = [x_2] - [x_1]$, taken modulo boundaries of singular $2$-chains, and composition is simply addition of chains (\autoref{261212.150022.804}).
The set of arrows from $x_1$ to $x_2$ is either empty or a torsor for the first homology group $\H_1 (\X; \ZZ)$.
In particular, the isotropy group at any point $x$, i.e., the group of arrows from $x$ to itself, is canonically $\H_1 (\X; \ZZ)$.
In fact, the groupoid $\rm{H}_1 (\X)$ satisfies a universal property amongst groupoids all of whose isotropy groups are identified with a single abelian group (\autoref{261212.150022.814}).
If $\X$ is path-connected, then $\rm{H}_1 (\X)$ is canonically the abelianisation $\Pi_1 (\X)^\rm{ab}$ of the fundamental groupoid $\Pi_1 (\X)$ (\autoref{261212.150022.809}).

If $\X$ is locally path-connected, Hausdorff, and semilocally simply connected \textit{in homology} (\autoref{261216.185500.001}), then $\rm{H}_1 (\X)$ is a Hausdorff topological groupoid whose groupoid anchor map $(s,t) : \rm{H}_1 (\X) \to \X \times \X$ is a covering map onto its image (\autoref{261212.150022.820}).
We also characterise this topology uniquely and show in what sense the local hypothesis on homology is necessary (\autoref{261217.131501.002}).
In particular, if $\X$ is a topological manifold, then so is $\rm{H}_1 (\X)$ (\autoref{261216.185500.002}).
If $\X$ is a differentiable manifold --- by which we mean a $\rm{C}^\infty$, real analytic, or complex manifold --- then $\rm{H}_1 (\X)$ is a Hausdorff Lie groupoid in the same category (\autoref{261212.150022.829}), and its Lie algebroid is canonically the tangent Lie algebroid of $\X$ (\autoref{261214.164501.001}).
If $\X$ is also connected, then the source fibre at any point $x$ is the universal abelian cover of $\X$ (\autoref{261212.150022.825}).

The construction extends to finitely differentiable manifolds and singular spaces.
Namely, if $\X$ is a manifold of class $\rm{C}^k$ for $0 \leq k \leq \infty$, then $\rm{H}_1 (\X)$ is a Hausdorff groupoid of class $\rm{C}^k$ (\autoref{261216.185500.003}).
If $\X$ is a reduced complex analytic space, then $\rm{H}_1 (\X)$ is a Hausdorff complex analytic groupoid with the same covering property (\autoref{261212.150022.909}).

Suppose now that $\X$ is a differentiable manifold and let $\omega$ be any closed one-form on $\X$.
Integration along chains defines a function
\begin{eqn}
	Z_\omega : \rm{H}_1 (\X) \too \CC
\qtext{given by}
	Z_\omega([c]) \coleq \int_c \omega
\fullstop
\end{eqn}
Restricting $Z_\omega$ to any isotropy group, we recover the period homomorphism of $\omega$.
Differentiating $Z_\omega$ at the identity arrows along the source fibres, we recover $\omega$ itself.
When $\X$ is connected, it turns out that every differentiable additive function on $\rm{H}_1 (\X)$ arises by integration of a unique closed one-form (\autoref{261215.104051.005}).
For a possibly disconnected manifold $\X$, a differentiable additive function arises in this way if and only if its restrictions to the isotropy groups agree under their canonical identifications with $\H_1 (\X; \ZZ)$ (\autoref{261214.182101.010}).
We classify all differentiable additive extensions of an integral from paths to chains when this condition is dropped (\autoref{261217.174200.005}).

On a Stein manifold, two arrows with the same endpoints can be distinguished by integrating a closed holomorphic one-form precisely when their difference has infinite order (\autoref{261217.112001.002}).
Nevertheless, global holomorphic functions separate all arrows. Indeed, for any reduced Stein space $\X$, the space of arrows of $\rm{H}_1 (\X)$ is Stein (\autoref{261217.112001.001}).

\paragraph*{Integrals and periods}
To see one advantage of $\rm{H}_1 (\X)$ over $\H_1 (\X; \ZZ)$, consider two different closed one-forms $\omega$ and $\omega'$ on a connected manifold $\X$, and suppose they have the same periods.
Then they necessarily differ by an exact one-form: $\omega' = \omega + \d{f}$ for some function $f$ on $\X$.
Their integrals, however, need not agree on chains with distinct endpoints. Indeed,
\begin{eqn}
	Z_{\omega'} ([c]) - Z_\omega ([c]) = \int_c \d{f} = f(x_2) - f(x_1)
\end{eqn}
for any chain $c$ from $x_1$ to $x_2$.
In fact, we can recover $\omega$ from the restriction of $Z_\omega$ to an arbitrarily small neighbourhood of the identity arrows, since
\begin{eqn}
	\d{Z_\omega} = t^\ast \omega - s^\ast \omega
\fullstop
\end{eqn}
We can see quite explicitly what information is missing from the period homomorphism.
Let $a$ be any arrow from $x_1$ to $x_2$.
Every other such arrow is of the form $a+h$ for a unique homology class $h \in \H_1 (\X; \ZZ)$, and $Z_\omega (a+h) = Z_\omega (a) + \op{Per} \omega (h)$.
Once the periods are known, we only need to know one integral between two prescribed endpoints to determine all the others.

Consider, for instance, $\omega = \d{z}/z$ and $\omega' = \d{z}/z + \d{z}$ on $\CC^\times$.
Both have period $2\pi i$ around the origin.
The integral of $\omega$ from $x_1$ to $x_2$ is $\log (x_2/x_1)$.
Specifying the logarithm branch amounts precisely to specifying the homology class of the path.
Thus,
\begin{eqn}
	\rm{H}_1 (\CC^\times) \cong \set[\big]{ (x_1, x_2, w) \in (\CC^\times)^2 \times \CC ~\big|~ e^w = x_2/x_1 }
\end{eqn}
and the two integrals are simply
\begin{eqn}
	Z_\omega (x_1,x_2,w) = w
\qqtext{and}
	Z_{\omega'} (x_1,x_2,w) = w+x_2-x_1
\fullstop
\end{eqn}
Thus, $Z_\omega$ and $Z_{\omega'}$ agree on every isotropy group and differ on \textit{every} arrow with distinct endpoints.
Fixing $x_1 = 1$ gives the usual Riemann surface of the logarithm.
Allowing $x_1$ to vary as well gives us the groupoid composition law,
\begin{eqn}
	(x_2,x_3,w_2) \circ (x_1,x_2,w_1) = (x_1,x_3,w_1+w_2)
\fullstop
\end{eqn}

Suppose we change the basepoint to some $y$.
A single positive turn around the origin based at $y$ gives the arrow $(y,y,2\pi i)$.
Then for any arrow $a$ from $x$ to $y$, we have
\begin{eqn}
	a^{-1} \circ (y,y,2\pi i) \circ a = (x,x,2\pi i)
\fullstop
\end{eqn}

Notice something strange about this familiar operation: in homology, the outward and return journeys cancel each other out.
Why, then, should we need a path from $x$ to $y$ at all?
In fact, we can regard any cycle $c$ as a chain from $x$ to $x$, wherever $x$ happens to be.
All that is required is that $\del c = [x] - [x]$.
The distinction becomes apparent as soon as $\X$ is disconnected.
For instance, if $\X$ is the disjoint union of a circle and an isolated point $x$, the circle represents a nontrivial isotropy arrow at $x$, although every loop based at $x$ is constant.

There is a geometric reason for allowing such arrows.
In a family of complex curves, a loop and a chosen basepoint may end up on different components of a limiting fibre.
The loop itself may vary continuously and retain a nonzero period, even if the limiting one-form vanishes identically on the component containing the basepoint.
It is precisely the outward and return journeys, which cancel each other out in homology, that become impossible in the limit.
We shall study this phenomenon in a future paper on the fibrewise first homology groupoid.

\paragraph*{Context}
This paper grew out of the author's work on the geometric convolution product \cite{Nikolaev2026Convolution}.
There, the integration contour for a convolution product lies in a complex curve which varies with the argument of the convolution, and both endpoints of the contour vary with it.
The problem of describing how these contours vary led us to consider chains with prescribed boundary in the fibres of a holomorphic submersion.
Here we study the groupoid of a single space and the functions on it obtained by integration.

The name \textit{first homology groupoid} and its description in terms of chains appear in the work of Gaiotto, Moore, and Neitzke on spectral networks \cite[Appendix~B.2]{GaiottoMooreNeitzke2013}.
In the context of coupled $2d$-$4d$ systems, the same authors consider homomorphisms from a groupoid to $\CC$ \cite[§2, after~(2.19)]{GaiottoMooreNeitzke2012}.
Kerr and Soibelman construct a groupoid from a homomorphism of abelian groups and a subset of its target \cite[Definition~3.6]{KerrSoibelman2017}.
At the level of sets, our construction is the case of the boundary homomorphism $\del : \C_1 (\X; \ZZ) / \B_1 (\X; \ZZ) \to \C_0 (\X; \ZZ)$ and the subset consisting of the points $[x]$.
They also consider a relative homology construction using vanishing thimbles \cite[p.~25]{KerrSoibelman2017}.
Here we ask which homomorphisms from the first homology groupoid to $\CC$ arise by integration.

A related observation was made by Voronov in his work on the non-Abelian Poincaré Lemma \cite[p.~2871, especially footnote~5]{Voronov2012}.
In considering parallel transport along paths with respect to a superconnection, Voronov was led to suggest the existence of a universal groupoid whose arrows might be interpreted as ``non-Abelian singular $1$-chains''.
The analogy with our construction is particularly suggestive.
Just as the integral of a scalar-valued one-form is additive under concatenation of paths, parallel transport is multiplicative.
Moreover, just as closedness of the one-form ensures that its integral depends only on the homology class of the path, flatness of an ordinary connection ensures that parallel transport depends only on its homotopy class.
It would be interesting to understand the precise relationship between these two constructions.

For a connected $\rm{C}^\infty$ manifold $\X$, the groupoid $\Pi_1 (\X)^\rm{ab}$ is the gauge groupoid of the universal abelian cover of $\X$.
This description occurs in the work of Contreras and Fernandes on genus integration \cite[Examples~2.11 and~3.7]{ContrerasFernandes2021}.
For a $\rm{C}^\infty$ manifold $\X$, differentiation of additive functions on $\Pi_1 (\X)$ at the identity arrows is the van Est map in degree one.
Since the source fibres of $\Pi_1 (\X)$ are simply connected, this map induces an isomorphism in degree-one cohomology \cite[Theorem~4]{Crainic2003}.
Every additive function on $\Pi_1 (\X)$ factors through $\Pi_1 (\X)^\rm{ab}$.
For disconnected $\X$, one must still determine how to extend the resulting function to the full first homology groupoid.
In \autoref{261214.182101.010} we characterise the extension given by integration and prove the same correspondence in the real analytic and holomorphic categories.

\paragraph*{AI Declaration}
ChatGPT Work (OpenAI GPT-6.3, model identifier \texttt{gpt-6.3-astra}) was used during the preparation of this article.
Its use was strictly limited to editorial feedback, suggestions for wording, bibliographic assistance, and proofreading.
The conceptual framework and mathematical proofs are entirely the author's own work, with the author retaining full accountability for the final content.

\paragraph*{Acknowledgements}
The author wishes to thank Marco Gualtieri, James Montaldi, and Theodore Voronov for helpful discussions and encouragement to complete this project.

\vspace{30pt}

\section{The First Homology Groupoid}
\label{261212.150022.799}

Let $\X$ be any topological space, and consider the group $\C_k (\X; \ZZ)$ of all finite singular $k$-chains on $\X$ with integer coefficients and boundary operator $\del$.
Recall that $1$-cycles form the subgroup $\Z_1 (\X; \ZZ) \subset \C_1 (\X; \ZZ)$ consisting of all $1$-chains $c$ satisfying $\del c = 0$, and the first homology group is the quotient
\begin{eqn}
	\H_1 (\X; \ZZ) = \Z_1 (\X; \ZZ) \big/ \B_1 (\X; \ZZ)
\end{eqn}
by the subgroup of $1$-boundaries $\del C$ where $C \in \C_2 (\X; \ZZ)$.
Throughout this section, by a \textit{component} of $\X$ we mean a path component.

\clearpage

\paragraph*{Chains between points}
Let us consider a variant of the first homology group in which $1$-chains are allowed to have distinct endpoints.
Namely, for any pair of points $x_1, x_2 \in \X$, consider the set of $1$-chains from $x_1$ to $x_2$,
\begin{eqntag}
\label{261212.150022.801}
	\rm{Z}_1 (x_1, x_2) = \rm{Z}_1 (\X) (x_1, x_2) \coleq \set[\big]{ c \in \C_1 (\X; \ZZ) ~\big|~ \del c = [x_2] - [x_1] }
\fullstop{,}
\end{eqntag}
where $[x_i] \in \C_0 (\X; \ZZ)$ is the $0$-chain given by the point $x_i$.
This set is nonempty precisely when $x_1$ and $x_2$ belong to the same path component of $\X$.
Indeed, in this case any path from $x_1$ to $x_2$ is such a chain, and the converse follows because $\H_0 (\X; \ZZ)$ is the free abelian group on the set of path components of $\X$.
But also note that a given $1$-chain from $x_1$ to $x_2$ may contain $1$-cycles entirely unrelated to its endpoints, possibly even supported in other path components of $\X$.

Although $\rm{Z}_1 (x_1, x_2)$ is not a subgroup of $\C_1 (\X; \ZZ)$ unless $x_1 = x_2$, it carries a natural free and transitive action by addition of the group of $1$-cycles $\Z_1 (\X; \ZZ)$ whenever $x_1$ and $x_2$ belong to the same path component of $\X$:
\begin{eqn}
	z \cdot c \coleq c + z \in \rm{Z}_1 (x_1, x_2)
\qqquad
\text{for all}
\quad
	c \in \rm{Z}_1 (x_1, x_2)~,~~
	z \in \Z_1 (\X; \ZZ)
\fullstop
\end{eqn}
In other words, if $\rm{Z}_1 (x_1, x_2)$ is nonempty, it is a torsor for $\Z_1 (\X; \ZZ)$.
In particular, for every $x \in \X$ there is a canonical identification 
\begin{eqn}
	\rm{Z}_1 (x, x) \cong \Z_1 (\X; \ZZ)
\fullstop
\end{eqn}
We will refer to elements $c \in \rm{Z}_1 (x_1, x_2)$ as \dfn{chains} from $x_1$ to $x_2$.

\paragraph*{Fixed-endpoint chain classes}
The subgroup $\B_1 (\X; \ZZ) \subset \Z_1 (\X; \ZZ)$ of $1$-boundaries defines an equivalence relation on the set $\rm{Z}_1 (x_1, x_2)$:
\begin{eqntag}
\label{261212.150022.802}
	c \sim c'
\qqiff
	c - c' = \del C \quad \text{for some $C \in \C_2 (\X; \ZZ)$}
\fullstop
\end{eqntag}
We will refer to such equivalence classes $[c]$ as \dfn{chain classes} (or simply \dfn{chains} if there is no danger of confusion).
We denote the set of chain classes from $x_1$ to $x_2$ by
\begin{eqntag}
\label{261212.150022.803}
	\rm{H}_1 (x_1, x_2) = \rm{H}_1 (\X) (x_1, x_2) \coleq \rm{Z}_1 (x_1, x_2) \big/ \B_1 (\X; \ZZ)
\fullstop
\end{eqntag}
Again, although this set is not a group unless $x_1 = x_2$, it is naturally a torsor for the first homology group $\H_1 (\X; \ZZ)$ whenever $x_1$ and $x_2$ belong to the same path component of $\X$.
Specifically, the choice of any reference chain $[c_0] \in \rm{H}_1 (x_1, x_2)$ determines a bijection
\begin{eqn}
	\rm{H}_1 (x_1, x_2) \simeq \H_1 (\X; \ZZ)
\qtext{sending}
	[c] \mapstoo [c - c_0]
\fullstop
\end{eqn}
In particular, for every $x \in \X$ there is a canonical identification
\begin{eqn}
	\rm{H}_1 (x, x) \cong \H_1 (\X; \ZZ)
\fullstop
\end{eqn}

\paragraph*{The first homology groupoid}
The prescribed endpoints of a chain $[c] \in \rm{H}_1 (x_1, x_2)$ are called its \dfn{source} $s([c]) \coleq x_1$ and \dfn{target} $t([c]) \coleq x_2$.
Notice that, strictly speaking, the source and target of a chain are additional prescribed information: e.g., the source of a chain $c \in \rm{Z}_1 (x,x)$ with equal endpoints cannot be recovered from the underlying singular $1$-chain $c \in \C_1 (\X; \ZZ)$ alone.
In particular, the zero chain $0 \in \C_1 (\X; \ZZ)$ defines a distinguished chain class $0 \in \rm{H}_1 (x,x)$ at every point of $\X$.

If $[c_1]$ has source $x_1$ and target $x_2$, and $[c_2]$ has source $x_2$ and target $x_3$, then $[c_1 + c_2]$ is well-defined and has source $x_1$ and target $x_3$.
This is enough structure to define a groupoid over $\X$ as follows.

\begin{definition}[first homology groupoid]
\label{261212.150022.804}
The \dfn{first homology groupoid} of a topological space $\X$ is the groupoid
\begin{eqn}
	\rm{H}_1 (\X) \coleq \Coprod_{(x_1, x_2) \in \X \times \X} \rm{H}_1 (\X) (x_1, x_2) \rightrightarrows \X
\end{eqn}
whose objects are the points of $\X$ and whose arrows from $x_1$ to $x_2$ are the chain classes from $x_1$ to $x_2$.
The identity arrow $1_x$ at $x$ is the class of the zero chain with both endpoints $x$, inversion is given by $[c]^{-1} \coleq [-c]$, and the composition law is given by addition:
\begin{eqn}
	[c_2] \circ [c_1] \coleq [c_1 + c_2]
\qtext{whenever}
	t([c_1]) = s([c_2])
\fullstop
\end{eqn}
\end{definition}

Let us summarise the preceding discussion in the language of groupoids.

\begin{lemma}[isotropy and translation by cycles]
\label{261217.174200.001}
Let $\X$ be a topological space.
For any two points $x,y$ in the same path component, the set of arrows $\rm{H}_1 (\X)(x,y)$ is canonically a torsor for the first homology group $\H_1 (\X; \ZZ)$.
In particular, the isotropy group at every point $x$ is canonically identified with $\H_1 (\X; \ZZ)$.
Denoting by $h_x$ the isotropy arrow at $x$ corresponding to $h \in \H_1 (\X; \ZZ)$, we have
\begin{eqntag}
\label{261212.150022.805}
	h_y \circ a = a \circ h_x = a + h
\end{eqntag}
for every arrow $a : x \to y$.
Thus, conjugation by any such arrow induces the identity on $\H_1 (\X; \ZZ)$.
\end{lemma}

\begin{remark}[relative homology]
\label{261212.150022.806}
Let $\D = \set{x_1, x_2} \subset \X$, allowing $x_1 = x_2$.
If $\D$ has the discrete topology, as is always the case when $\X$ is Hausdorff, then $\rm{H}_1 (x_1, x_2)$ is canonically identified with the fibre over $[x_2] - [x_1]$ of the connecting homomorphism
\begin{eqn}
	\H_1 (\X, \D; \ZZ) \xrightarrow{\ \del\ } \H_0 (\D; \ZZ)
\fullstop
\end{eqn}
Indeed, $\H_0 (\D; \ZZ) = \C_0 (\D; \ZZ)$, and all singular $1$-simplices in $\D$ are constant and hence boundaries.
For a general space one obtains the same description by using the discrete set of marked points $\D_\rm{disc}$ and the mapping cone of the chain map 
\begin{eqn}
	\C_\bullet(\D_\rm{disc}; \ZZ) \to \C_\bullet(\X; \ZZ)
\fullstop
\end{eqn}
With the convention $\del(c, d) = (\del c + i_\ast d, -\del d)$ for the cone of $i_\ast$, the boundary map to $\H_0 (\D_\rm{disc}; \ZZ)$ is induced by $(c, d) \mapsto -d$.
\end{remark}

\subsection{Comparison with the Fundamental Groupoid}
\label{261212.150022.807}

Let us compare the first homology groupoid with the more familiar \textit{first homotopy groupoid} $\Pi_1 (\X) \rightrightarrows \X$, commonly known as the \textit{fundamental groupoid}.
For completeness, let us recall its definition.

\begin{definition}[fundamental groupoid]
\label{261215.105112.001}
For any two points $x_1, x_2$ of a topological space $\X$, denote by $\Pi_1 (x_1, x_2) = \Pi_1 (\X) (x_1, x_2)$ the set of homotopy classes of continuous paths $\gamma : [0,1] \to \X$ from $x_1$ to $x_2$, where the homotopies are required to fix both endpoints.
The \dfn{fundamental groupoid} of $\X$ is the groupoid
\begin{eqn}
	\Pi_1 (\X) \coleq \Coprod_{(x_1, x_2) \in \X \times \X} \Pi_1 (\X) (x_1, x_2) \rightrightarrows \X
\end{eqn}
whose objects are the points of $\X$ and whose arrows from $x_1$ to $x_2$ are these fixed-endpoint homotopy classes.
The identity arrow $1_x$ at $x$ is the class of the constant path at $x$, inversion is given by reversal of paths, and composition is given by concatenation
\begin{eqn}
	[\gamma_2] \circ [\gamma_1] \coleq [\gamma_2 \circ \gamma_1]
\qtext{whenever}
	\gamma_1(1) = \gamma_2(0)
\fullstop{,}
\end{eqn}
where $\gamma_2 \circ \gamma_1$ traverses first $\gamma_1$ and then $\gamma_2$.
\end{definition}

The isotropy group at $x \in \X$ is the fundamental group $\pi_1 (\X, x)$, which depends only on the component of $\X$ containing $x$ and the choice of basepoint $x$.

\paragraph*{The comparison functor}
Every fixed-endpoint homotopy class of paths determines a chain class with the same endpoints, yielding a canonical \dfn{comparison functor}
\begin{eqntag}
\label{261212.150022.808}
	\op{ab} : \Pi_1 (\X) \too \rm{H}_1 (\X)
\qtext{sending}
	[\gamma]_\rm{homotopy} \mapstoo [\gamma]_\rm{homology}
\fullstop
\end{eqntag}
Indeed, every continuous path from $x_1$ to $x_2$ is in particular a singular $1$-simplex and hence a $1$-chain from $x_1$ to $x_2$.
By the usual prism construction in singular homology, two paths homotopic relative to their endpoints determine homologous $1$-chains.
Furthermore, subdivision of a singular $1$-simplex preserves its chain class, so concatenation of paths corresponds to addition of their chain classes.
Consequently, $\op{ab}$ is indeed a functor.

\paragraph*{Abelianisation of the fundamental groupoid}
Recall that the \dfn{abelianisation} of a groupoid $\G$, denoted by $\G^\rm{ab}$, is the quotient obtained by dividing out each isotropy group by its commutator subgroup.
More precisely, it has the same objects as $\G$, and two arrows $g, g' : x_1 \to x_2$ are identified if and only if $(g')^{-1} \circ g$ belongs to the commutator subgroup of the isotropy group at $x_1$.
Conjugation preserves these subgroups, so the quotient is well-defined.
The quotient functor is universal amongst functors from $\G$ to groupoids with abelian isotropy groups.

Since the isotropy groups of $\rm{H}_1 (\X)$ are abelian by construction, the comparison functor \eqref{261212.150022.808} therefore factors canonically through the abelianisation $\Pi_1 (\X)^\rm{ab}$ of the fundamental groupoid.
We denote its image by $\rm{H}_1^\rm{sc} (\X)$.
The superscript `$\rm{sc}$' stands for \textit{source-connected}, for reasons that will become clear in \autoref{261212.150022.825} below.

\begin{theorem}[comparison functor]
\label{261212.150022.809}
For any topological space $\X$, the comparison functor $\op{ab} : \Pi_1 (\X) \to \rm{H}_1 (\X)$ has a canonical factorisation
\begin{eqntag}
\label{261212.150022.810}
	\Pi_1 (\X) \too \Pi_1 (\X)^\rm{ab} \iso \rm{H}_1^\rm{sc} (\X) \injj \rm{H}_1 (\X)
\fullstop
\end{eqntag}
For any two points $x, y$ of the same path component $\X_0$ of $\X$, there is a canonical identification
\begin{eqntag}
\label{261212.150022.811}
	\rm{H}_1 (\X) (x, y) \cong \rm{H}_1 (\X_0) (x, y) \times \H_1 (\X \setminus \X_0; \ZZ)
\fullstop{,}
\end{eqntag}
under which the image of $\op{ab}$ consists precisely of the pairs $([c], 0)$.
In particular, if $\X$ is path-connected, then 
\begin{eqn}
	\Pi_1 (\X)^\rm{ab} \cong \rm{H}_1 (\X)
\fullstop
\end{eqn}
\end{theorem}

\begin{proof}
On a path-connected space every chain class with prescribed endpoints is represented by a path.
Indeed, given a chain $c$ from $x$ to $y$ and any path $\gamma$ from $x$ to $y$, the difference $c - \gamma$ is a $1$-cycle whose homology class is represented by a loop $\ell$ based at $x$ by the Hurewicz Theorem in degree one \cite[Theorem 2A.1]{Hatcher2002}.
Consequently, the concatenation of $\ell$ and $\gamma$ represents $[c]$.
Furthermore, two paths with the same endpoints determine the same chain class precisely when the loop obtained by concatenating one path with the reverse of the other belongs to the commutator subgroup of the fundamental group, again by the Hurewicz Theorem.

In general, every singular simplex lies in a single path component of $\X$.
The decomposition of the singular chain complex into the direct sum of the chain complexes of the components gives \eqref{261212.150022.811}.
Applying the first part of the proof to $\X_0$ proves the remaining assertions.
\end{proof}

Thus, on a possibly disconnected space, every chain class admits a representative consisting of a path between its endpoints together with finitely many closed loops supported in other components of $\X$.

\begin{example}[a circle and an isolated point]
\label{261212.150022.812}
Let $\X$ be the disjoint union of a circle and an isolated point $x$.
There is only one path in $\X$ starting at $x$, namely the constant path.
Thus, the comparison functor at $x$ is the homomorphism
\begin{eqn}
	0 = \pi_1 (\X, x) \too \rm{H}_1 (\X) (x,x) \cong \H_1 (\X; \ZZ) \cong \ZZ
\fullstop
\end{eqn}
The generator on the right is one positive circuit of the circle regarded as a chain with both endpoints $x$.
\end{example}

\subsection{Functoriality and Universal Property}
\label{261212.150022.813}

Let us now consider the functorial properties of the first homology groupoid.
Recall that any continuous map between topological spaces induces a homomorphism between their first homology groups, and that this homomorphism depends only on the homotopy class of the map.
At the level of groupoids, a homotopy between two maps induces a natural isomorphism between the corresponding functors.

\begin{proposition}[functoriality]
\label{261215.105112.002}
Every continuous map $f : \X \to \Y$ induces functors
\begin{eqns}
	f_\ast : \Pi_1 (\X) \too \Pi_1 (\Y)
&\qtext{sending}
	[\gamma] \mapstoo [f_\ast \gamma]
\fullstop{,}
\\
	f_\ast : \rm{H}_1 (\X) \too \rm{H}_1 (\Y)
&\qtext{sending}
	[c] \mapstoo [f_\ast c]
\fullstop
\end{eqns}
The assignment $f \mapsto f_\ast$ preserves identities and composition, and the following diagram commutes
\begin{eqn}
\begin{tikzcd}
	\Pi_1 (\X)
		\ar[r, "f_\ast"]
		\ar[d, "\op{ab}"']
&	\Pi_1 (\Y)
		\ar[d, "\op{ab}"]
\\
	\rm{H}_1 (\X)
		\ar[r, "f_\ast"']
&	\rm{H}_1 (\Y)
\end{tikzcd}
\end{eqn}
In particular, $f_\ast$ maps $\rm{H}_1^\rm{sc} (\X)$ into $\rm{H}_1^\rm{sc} (\Y)$.

Furthermore, for either $\Pi_1 (\X)$ or $\rm{H}_1 (\X)$, any homotopy $H$ between two continuous maps $f_0, f_1 : \X \to \Y$ induces a natural isomorphism $(f_0)_\ast \Rightarrow (f_1)_\ast$ whose component at $x \in \X$ is the homotopy class or the homology class, respectively, of the path $\eta_x : t \mapsto H(x,t)$.
In particular, a homotopy equivalence induces equivalences of fundamental groupoids and of first homology groupoids.
\end{proposition}

\begin{proof}
Given a path $\gamma$ in $\X$, the path $f_\ast \gamma \coleq f \circ \gamma$ in $\Y$ depends, up to fixed-endpoint homotopy, only on the fixed-endpoint homotopy class of $\gamma$.
Moreover, composition with $f$ preserves concatenation of paths.
Thus, we obtain the first functor.

Similarly, the induced map on singular chains commutes with the boundary operator and preserves addition.
Thus, $f_\ast$ is well-defined on chain classes and preserves composition, giving the second functor.

Functoriality in both cases is immediate, and both routes around the diagram send the homotopy class of a path $\gamma$ to the homology class of $f \circ \gamma$.

Now, let $H : \X \times [0,1] \to \Y$ be a homotopy from $f_0$ to $f_1$.
For any path $\gamma$ from $x_1$ to $x_2$ in $\X$, the map
\begin{eqn}
	[0,1]^2 \too \Y
\qtext{given by}
	(u,t) \mapstoo H(\gamma(u),t)
\end{eqn}
exhibits the two paths $(f_1 \circ \gamma) \circ \eta_{x_1}$ and $\eta_{x_2} \circ (f_0 \circ \gamma)$ as homotopic relative to their endpoints.
This proves the required naturality for the fundamental groupoid.

Likewise, let $c$ be a chain from $x_1$ to $x_2$.
Applying the prism operator of $H$ to $c$ and using $\del c = [x_2] - [x_1]$, we see that $(f_1)_\ast c - (f_0)_\ast c - \eta_{x_2} + \eta_{x_1}$ is a boundary.
In other words,
\begin{eqn}
	(f_1)_\ast ([c]) \circ [\eta_{x_1}] = [\eta_{x_2}] \circ (f_0)_\ast ([c])
\fullstop{,}
\end{eqn}
which proves the required naturality for the first homology groupoid.
\end{proof}

Recall that the abelianisation of $\Pi_1 (\X)$ is universal amongst functors from $\Pi_1 (\X)$ to groupoids with abelian isotropy groups.
By \autoref{261212.150022.809}, this is precisely the universal property of the subgroupoid $\rm{H}_1^\rm{sc} (\X) \subset \rm{H}_1 (\X)$.

To obtain a universal property of the full groupoid $\rm{H}_1 (\X)$, we must also take account of the canonical identification of \textit{all} its isotropy groups with $\H_1 (\X; \ZZ)$, even at points belonging to different components of $\X$.

\begin{theorem}[universal property]
\label{261212.150022.814}
Let $\X$ be a topological space.
Let $\G$ be a groupoid, let $\A$ be an abelian group, and suppose that for every object $u$ of $\G$ we are given an isomorphism $j_u : \A \iso \Aut_\G (u)$ such that
\begin{eqn}
	j_v(a) \circ g = g \circ j_u(a)
\qqtext{for every}
	g : u \to v \qtext{in} \G
\qtext{and}
	a \in \A
\fullstop
\end{eqn}
Then every functor $F : \Pi_1 (\X) \to \G$ admits a unique factorisation
\begin{eqn}
\begin{tikzcd}
	\Pi_1 (\X)
		\ar[r, "F"]
		\ar[d, "\op{ab}"']
&	\G
\\
	\rm{H}_1 (\X)
		\ar[ur, "\hat{F}"']
\end{tikzcd}
\end{eqn}
for which there is a \textit{single} homomorphism $\chi : \H_1 (\X; \ZZ) \to \A$ such that
\begin{eqn}
	\hat{F}(h_x) = j_{F(x)}\big( \chi(h) \big)
\qqtext{for all}
	x \in \X~, \quad h \in \H_1 (\X; \ZZ)
\fullstop
\end{eqn}
This factorisation is natural in $\X$.
\end{theorem}

\begin{proof}
Let $F : \Pi_1 (\X) \to \G$ be any functor.
Since the isotropy groups of $\G$ are abelian, $F$ factors uniquely through a functor $F_0 : \rm{H}_1^\rm{sc} (\X) \to \G$ by \autoref{261212.150022.809}.
Restricting $F_0$ to the isotropy group at any point $x$ of a component $\X_i \subset \X$ and composing with $j_{F_0(x)}^{-1}$ yields a homomorphism $\chi_i : \H_1 (\X_i; \ZZ) \to \A$.
Since conjugation by $g : u \to v$ takes $j_u(a)$ to $j_v(a)$, this homomorphism is independent of the choice of $x \in \X_i$.
Thus, we obtain a canonical homomorphism
\vspace{-3pt}
\begin{eqn}
	\chi : \H_1 (\X; \ZZ) \cong \Oplus_i \H_1 (\X_i; \ZZ) \too \A
\vspace{-3pt}
\end{eqn}
whose restriction to each summand is $\chi_i$.

Now, given any arrow $a : x \to y$ of $\rm{H}_1 (\X)$, choose an arrow $b : x \to y$ of $\rm{H}_1^\rm{sc} (\X)$.
Then $h \coleq a - b \in \H_1 (\X; \ZZ)$ and $a = b \circ h_x$.
So the only possible definition of $\hat{F}$ on arrows is
\vspace{-3pt}
\begin{eqn}
	\hat{F}(a) \coleq F_0(b) \circ j_{F_0(x)}\big( \chi(a - b) \big)
\fullstop
\vspace{-3pt}
\end{eqn}
Indeed, replacing $b$ by $b + k$ for some $k \in \H_1 (\X_i; \ZZ)$ replaces the first factor by
\vspace{-3pt}
\begin{eqn}
	F_0(b) \circ j_{F_0(x)}(\chi_i(k))
\vspace{-3pt}
\end{eqn}
and subtracts $\chi_i(k)$ from the argument of $j_{F_0(x)}$ in the second factor.
Thus, $\hat{F}(a)$ is well-defined.
Compatibility with composition follows immediately from \eqref{261212.150022.805} and the compatibility of the isomorphisms $j_u$ with conjugation.
Finally, naturality in $\X$ follows from uniqueness, since for every continuous map $f : \X \to \Y$ we have $f_\ast (h_x) = (f_\ast h)_{f(x)}$.
\end{proof}

\enlargethispage{2\baselineskip}

\begin{corollary}[extension of additive functions]
\label{261217.131501.001}
Let $\X$ be a topological space and let $\A$ be an abelian group.
Every function $Z : \rm{H}_1^\rm{sc} (\X) \to \A$ which is additive under composition admits a unique additive extension $\hat{Z} : \rm{H}_1 (\X) \to \A$ such that
\begin{eqn}
    \hat{Z}(h_x) = \hat{Z}(h_y)
\qqtext{for all}
    x,y \in \X~, \quad h \in \H_1 (\X; \ZZ)
\fullstop
\end{eqn}
\end{corollary}

\begin{proof}
Apply \autoref{261212.150022.814} to the functor $Z \circ \op{ab} : \Pi_1 (\X) \to \A$.
Since the image of $\op{ab}$ is precisely $\rm{H}_1^\rm{sc} (\X)$, the resulting factorisation restricts to $Z$ on this subgroupoid.
The condition on the isotropy groups is exactly the one in \autoref{261212.150022.814}.
\end{proof}

\subsection{Topological Structure}
\label{261212.150022.819}

So far we have regarded the first homology groupoid $\rm{H}_1 (\X)$ of a topological space $\X$ simply as a groupoid in sets.
Let us now describe a natural topology on $\rm{H}_1 (\X)$ in terms of the variation of the endpoints of a chain.
For the analogous construction of the topology on the fundamental groupoid, one usually assumes that $\X$ is locally path-connected and semilocally simply connected; recall that the latter means every point $x \in \X$ has a neighbourhood in which every loop is nullhomotopic in $\X$.
Here, a weaker assumption is sufficient: we can replace ``nullhomotopic'' by ``nullhomologous''.

\begin{definition}[semilocally simply connected in homology]
\label{261216.185500.001}
We say that a topological space $\X$ is \dfn{semilocally simply connected in homology} if every point $x \in \X$ has an open neighbourhood $\U$ in which every loop is nullhomologous in $\X$.
In other words, every loop in $\U$ bounds a singular $2$-chain in $\X$, though it need not bound one in $\U$.
Since $\H_1 (\U; \ZZ)$ is generated by the classes of loops, this is equivalent to requiring that the homomorphism
\vspace{-3pt}
\begin{eqn}
	\H_1 (\U; \ZZ) \too \H_1 (\X; \ZZ)
\vspace{-5pt}
\end{eqn}
induced by inclusion $\U \inj \X$ be zero.
\end{definition}

Every locally path-connected space which is semilocally simply connected is also semilocally simply connected in homology.
This is because every loop which is nullhomotopic in $\X$ is also nullhomologous in $\X$.
The converse is false even for locally path-connected spaces, as we shall see in \autoref{261216.144921.001}.

\begin{theorem}[topological structure]
\label{261212.150022.820}
Let $\X$ be a locally path-connected Hausdorff space that is semilocally simply connected in homology.
Then $\rm{H}_1 (\X)$ carries a natural structure of Hausdorff topological groupoid for which
\vspace{-3pt}
\begin{eqn}
	(s, t) : \rm{H}_1 (\X) \too \C_\X \coleq \Coprod_i \X_i \times \X_i \subset \X \times \X
\vspace{-3pt}
\end{eqn}
is a covering map, where $\X_i$ are the connected components of $\X$.
The subgroupoid $\rm{H}_1^\rm{sc} (\X)$ is open and closed in $\rm{H}_1 (\X)$.
Every continuous map between such spaces induces a continuous functor.
\end{theorem}

Here, $\C_\X$ is, in words, the set of all points $(x_1, x_2) \in \X \times \X$ such that $x_1, x_2$ lie in the same connected component of $\X$.

\vspace{-5pt}

\begin{proof}
Let $[c] \in \rm{H}_1 (\X)$ be any chain class with source $x_1$ and target $x_2$, and choose path-connected open neighbourhoods $\U_1, \U_2$ of $x_1, x_2$, respectively, satisfying the hypothesis.
For every pair of points $(y_1, y_2) \in \U_1 \times \U_2$, choose paths $\alpha_i$ from $x_i$ to $y_i$ in $\U_i$.
Consider the map
\vspace{-5pt}
\begin{eqntag}
\label{261212.150022.821}
	\U_1 \times \U_2 \injj \rm{H}_1 (\X)
\qtext{sending}
	(y_1, y_2) \mapstoo [c + \alpha_2 - \alpha_1]
\fullstop
\vspace{-5pt}
\end{eqntag}
It is well-defined because replacing $\alpha_i$ by any other such path changes the chain by a cycle in $\U_i$, which is homologous to zero in $\X$.
Moreover, its composition with $(s, t)$ is the inclusion of $\U_1 \times \U_2$ in $\C_\X$.

\enlargethispage{\baselineskip}

We take the images of all the maps \eqref{261212.150022.821} as a basis for the topology on $\rm{H}_1 (\X)$.
Indeed, if two such images contain the same chain class, choose smaller path-connected neighbourhoods of its endpoints inside the corresponding intersections.
The chart obtained from this chain class and these smaller neighbourhoods is contained in both images.
In particular, each map \eqref{261212.150022.821} is a homeomorphism onto an open subset of $\rm{H}_1 (\X)$.

Keeping $\U_1, \U_2$ fixed and letting $[c]$ vary over $\rm{H}_1 (x_1, x_2)$, we obtain disjoint open sets exhausting the inverse image of $\U_1 \times \U_2$.
This follows at once by moving the endpoints back from $y_i$ to $x_i$.
Thus, $(s, t)$ is a covering map and, in particular, $\rm{H}_1 (\X)$ is Hausdorff.
The component in the second factor of \eqref{261212.150022.811} is constant throughout each such chart.
It follows in particular that $\rm{H}_1^\rm{sc} (\X)$ is both open and closed in $\rm{H}_1 (\X)$.
Finally, in the local coordinates \eqref{261212.150022.821} centred at the respective arrows, the identity section, inversion, and composition are given by
\begin{eqntag}
\label{261212.150022.822}
	x \mapstoo (x, x), \qquad (x_1, x_2) \mapstoo (x_2, x_1), \qquad (x_1, x_2, x_3) \mapstoo (x_1, x_3)
\fullstop
\end{eqntag}
For the last map, the two paths used to move the intermediate point cancel.
Similarly, the functor induced by a continuous map $f : \X \to \Y$ is locally given by $(x_1, x_2) \mapsto (f(x_1), f(x_2))$ after shrinking the neighbourhoods in $\X$ if necessary.
\end{proof}

\begin{remark}
\label{261218.103834.558}
It is instructive to compare this construction with the classical construction of the topology on the fundamental groupoid.
Suppose, for the moment, that $\X$ is locally path-connected and semilocally simply connected.
Brown and Danesh-Naruie \cite[Theorem~1 and Lemma~2]{BrownDaneshNaruie1975} construct a natural topology on any quotient of $\Pi_1 (\X)$ by a wide, totally disconnected, normal subgroupoid.
Taking the commutator subgroup of each isotropy group, we obtain precisely the topology of \autoref{261212.150022.820} on the subgroupoid
\begin{eqn}
	\Pi_1 (\X)^\rm{ab} \cong \rm{H}_1^\rm{sc} (\X)
\fullstop
\end{eqn}
Indeed, their basic neighbourhoods are obtained by adjoining short paths at either end of a given path, which amounts in homology to adding the chain $\alpha_2 - \alpha_1$ in \eqref{261212.150022.821}.
For the fundamental groupoid itself, this topology is also known as the \textit{whisker topology}.
Holkar, Hossain, and Kulkarni \cite[Proposition~3.5 and Theorem~3.9]{HolkarHossainKulkarni2024} show that it coincides with the quotient topology induced by the compact-open topology on the space of paths.

There are two respects in which the construction of \autoref{261212.150022.820} goes further.
Firstly, we can vary the endpoints of \textit{any} chain, whether or not its class admits a representative given by a path.
Secondly, the independence of the choices of the short paths $\alpha_1$ and $\alpha_2$ requires only that the loops in the respective neighbourhoods be nullhomologous in $\X$.
In fact, we shall see in \autoref{261217.131501.002} that this weaker local hypothesis is also necessary for the covering topology in the sense made precise there.	
\end{remark}

\begin{example}[a space semilocally simply connected in homology but not in homotopy]
\label{261216.144921.001}
Let $\Y$ be the presentation complex of a finite presentation of the alternating group $A_5$.
Then $\X \coleq \prod_{n=1}^\infty \Y$ 
is a path-connected, locally path-connected Hausdorff space.
Every basic open neighbourhood of a point $x$ restricts only finitely many coordinates.
By varying any one of the remaining coordinates, we obtain a copy of $\Y$ through $x$ in this neighbourhood.
Since projection onto that coordinate gives a retraction, the inclusion of this copy of $\Y$ induces an injection on fundamental groups.
Thus, $\X$ is nowhere semilocally simply connected.

On the other hand, $\H_1 (\X; \ZZ) = 0$.
Indeed, $\pi_1 (\X, x) \cong \prod_{n=1}^\infty A_5$ 
Since $A_5$ is perfect and finite, there is a uniform bound on the number of commutators needed to express any of its elements.
Padding the shorter products with trivial commutators, we can therefore write every element of $\prod_{n=1}^\infty A_5$ as a finite product of commutators, coordinate by coordinate.
Thus, \autoref{261212.150022.820} applies, and $\rm{H}_1 (\X)$ is simply the pair groupoid of $\X$.
\end{example}

\begin{proposition}[the covering topology]
\label{261217.131501.002}
Let $\X$ be a locally path-connected Hausdorff space.
Then $\X$ is semilocally simply connected in homology if and only if $\rm{H}_1 (\X)$ admits a topology making it a topological groupoid with the following properties.
\begin{enumerate}
\item The anchor $(s,t) : \rm{H}_1 (\X) \to \C_\X$ is a covering map.
\item For every path $\gamma : [0,1] \to \X$, the map
\begin{eqn}
    [0,1] \too \rm{H}_1 (\X)
\qtext{sending}
    u \mapstoo [\gamma|_{[0,u]}]
\end{eqn}
is continuous, where each initial segment is reparametrised on $[0,1]$.
\end{enumerate}
When it exists, this topology is unique.
\end{proposition}

\enlargethispage{\baselineskip}

\begin{proof}
If $\X$ is semilocally simply connected in homology, the topology of \autoref{261212.150022.820} has both properties.
Indeed, near any $u_0 \in [0,1]$, the initial segments lie in the chart \eqref{261212.150022.821} centred at $[\gamma|_{[0,u_0]}]$, with coordinates $(\gamma(0),\gamma(u))$.

Conversely, suppose that such a topology exists.
Fix $x \in \X$ and choose a path-connected open neighbourhood $\U$ of $x$ such that $\U \times \U$ is evenly covered.
For a loop in $\U$ based at $x$, the classes of its initial segments form a continuous path in the sheet containing $1_x$.
Since the anchor is injective on this sheet, the path ends at $1_x$.
Thus every loop in $\U$ based at $x$ is nullhomologous in $\X$.
By path-connectedness of $\U$, the same holds for every loop in $\U$.

To prove uniqueness, fix an arrow $a : x_1 \to x_2$.
Choose path-connected open neighbourhoods $\U_i$ of $x_i$ as in the proof of \autoref{261212.150022.820}, small enough that $\U_1 \times \U_2$ is evenly covered in the given topology.
For $y_i \in \U_i$, choose paths $\alpha_i$ in $\U_i$ from $x_i$ to $y_i$ and put $a_i(u) \coleq [\alpha_i|_{[0,u]}]$.
Then
\begin{eqn}
    u \mapstoo a_2(u) \circ a \circ a_1(u)^{-1}
\end{eqn}
is a continuous path starting at $a$ and projecting to $u \mapsto (\alpha_1(u),\alpha_2(u))$.
Its endpoint is therefore the unique arrow over $(y_1,y_2)$ in the sheet containing $a$.
This is precisely the value of \eqref{261212.150022.821} at $(y_1,y_2)$.
Thus the two topologies have a common neighbourhood basis at every arrow.
\end{proof}

\begin{example}[the Hawaiian earring]
\label{261212.150022.823}
Consider the union in $\RR^2$ of the circles of radius $1/n$ centred at $(1/n, 0)$, for $n = 1, 2, \ldots$.
Every neighbourhood of the origin contains an entire circle.
Its positive generator remains nonzero in the homology of the union, because collapsing all the other circles to the origin defines a continuous retraction onto this circle.
Thus, the abstract first homology groupoid exists, but no covering topology with the preceding continuity property is possible.
\end{example}

\begin{proposition}[topological manifolds]
\label{261216.185500.002}
Let $\X$ be a topological manifold of dimension $n$.
Then the spaces of arrows of the groupoids
\begin{eqn}
	\Pi_1 (\X)~, \qquad \rm{H}_1^\rm{sc} (\X)~, \qquad \rm{H}_1 (\X)
\end{eqn}
are Hausdorff topological manifolds of dimension $2n$.
In each case, $(s,t)$ is a covering map of $\C_\X$, and $s$ and $t$ are locally projections onto a factor of a product of two open balls.
\end{proposition}

\begin{proof}
Every point of $\X$ has a basis of coordinate balls, so \autoref{261212.150022.820} applies to $\X$.
Let $[\gamma] \in \Pi_1 (\X)$ be a path class with source $x_1$ and target $x_2$.
In the notation of the proof of \autoref{261212.150022.820}, take $\U_1, \U_2$ to be coordinate balls about $x_1, x_2$, respectively.
Then the analogue of \eqref{261212.150022.821} for the fundamental groupoid is the map
\begin{eqn}
	\U_1 \times \U_2 \injj \Pi_1 (\X)
\qtext{sending}
	(y_1, y_2) \mapstoo [\alpha_2 \circ \gamma \circ \alpha_1^{-1}]
\fullstop
\end{eqn}
Indeed, since each $\U_i$ is simply connected, the homotopy class of $\alpha_i$ relative to its endpoints is independent of the choice of $\alpha_i$.
Applying the comparison functor $\op{ab}$ to this map, we recover precisely \eqref{261212.150022.821} for $c = \gamma$.
The corresponding charts give a covering of $\C_\X$ by the same argument as for chains, with homotopy in place of homology.
The space of arrows is Hausdorff in each case since the base of the covering is Hausdorff.
In these charts $s$ and $t$ are the two projections, and the dimension assertion follows.
It remains to verify second countability.

Since $\X$ is second-countable, we may choose a countable basis of contractible open subsets.
Subdivide each path into a finite number of paths in these open subsets and at each junction choose a smaller basis neighbourhood in the overlap.
For fixed endpoints these finite lists determine the homotopy class of the path.
Indeed, we can join corresponding junctions in the smaller neighbourhoods and use simple connectedness in the larger ones.
Consequently, there are at most countably many path classes for each pair of endpoints.
Since $\X$ has at most countably many connected components, the same is true of the homology classes of chains with prescribed endpoints by \autoref{261212.150022.809}.
Thus, over each product of two basis neighbourhoods in $\C_\X$ there are at most countably many sheets of each of the three coverings.
The sheets thus form a countable basis for each space of arrows.
\end{proof}

\subsection{The Universal Abelian Cover}
\label{261212.150022.824}

Let $\X$ be a locally path-connected Hausdorff space.
Choose a point $x_0 \in \X$ and let $\X_0 \subset \X$ be the connected component containing $x_0$.
Suppose $\X_0$ admits a universal cover, and let $q : \tilde{\X}_0 \to \X_0$ be the universal cover based at $x_0$.
Recall that the \dfn{universal abelian cover} of $\X_0$ is the intermediate cover
\begin{eqn}
	\tilde{\X}_0 \too \tilde{\X}_0^\rm{ab} \too \X_0
\end{eqn}
obtained by taking the quotient of the universal cover by the action of the fundamental group's commutator subgroup:
\begin{eqntag}
\label{261116.175920.606}
	q^\rm{ab} : \tilde{\X}_0^\rm{ab} \too \X_0
\qtext{where}
	\tilde{\X}_0^\rm{ab} \coleq \tilde{\X}_0 \big/ [\pi_1 (\X_0, x_0), \pi_1 (\X_0, x_0)]
\fullstop
\end{eqntag}
It is a connected regular cover of $\X_0$ whose group of deck transformations is canonically identified with the first homology group
\begin{eqn}
	\pi_1 (\X_0, x_0)^\rm{ab} \cong \H_1 (\X_0; \ZZ)
\fullstop
\end{eqn}
Note that, despite its name, the universal abelian cover need not have an abelian fundamental group or even trivial first homology group.
Indeed, its fundamental group is canonically identified with the commutator subgroup
\begin{eqn}
	\pi_1 (\tilde{\X}_0^\rm{ab}, \tilde{x}_0^\rm{ab}) \cong [\pi_1 (\X_0, x_0), \pi_1 (\X_0, x_0)]
\end{eqn}
where $\tilde{x}_0^\rm{ab}$ is the distinguished point lying over $x_0$.
Thus, the term \textit{abelian} refers to the group of deck transformations rather than to the fundamental group of the covering space.

More generally, we can dispense with the existence of a universal cover if $\X$ is semilocally simply connected in homology.
Indeed, the Hurewicz homomorphism
\begin{eqn}
	\pi_1 (\X_0, x_0) \too \H_1 (\X_0; \ZZ)
\end{eqn}
is surjective with kernel the commutator subgroup.
Even when $\X_0$ has no universal cover, the cover corresponding to this subgroup exists under our hypotheses, as we shall see presently, and we call it the \dfn{universal abelian cover} of $\X_0$ based at $x_0$, denoted $\tilde{\X}_0^\rm{ab} \to \X_0$.
It is universal amongst connected pointed regular covers with abelian group of deck transformations.

\begin{proposition}[source fibres and the universal abelian cover]
\label{261212.150022.825}
Let $\X$ be a locally path-connected Hausdorff space that is semilocally simply connected in homology.
Let $\X_0$ be the component of $x_0 \in \X$, and put $\Lambda_0 \coleq \H_1 (\X_0; \ZZ)$.
Then there are canonical identifications of the source fibre of $\rm{H}_1 (\X)$ over $x_0$ and of the restriction of $\rm{H}_1 (\X)$ to $\X_0$ given by
\begin{eqntag}
\label{261212.150022.826}
	s^{-1} (x_0) \cong \tilde{\X}^\rm{ab}_{0} \times \H_1 (\X \setminus \X_0; \ZZ)
\end{eqntag}
and
\begin{eqntag}
\label{261212.150022.827}
	\rm{H}_1 (\X)|_{\X_0} \cong \big( (\tilde{\X}^\rm{ab}_{0} \times \tilde{\X}^\rm{ab}_{0}) \big/ \Lambda_0 \big) \times \H_1 (\X \setminus \X_0; \ZZ)
\fullstop
\end{eqntag}
Here, the group $\Lambda_0$ acts diagonally by deck transformations on the two copies of the universal abelian cover, and $\H_1 (\X \setminus \X_0; \ZZ)$ is regarded as a discrete space.
The component of $1_{x_0}$ in $s^{-1}(x_0)$ is the source fibre of $\rm{H}_1^\rm{sc} (\X)$, and its target projection is the universal abelian cover of $\X_0$.
\end{proposition}

\enlargethispage{0.5\baselineskip}

\begin{proof}
We first identify the connected component of the identity in each source fibre, and then recover the entire groupoid.

\caps{Source fibres.}
Restrict the covering of \autoref{261212.150022.820} to $\set{x_0} \times \X_0$ and take the connected component containing the identity arrow $1_{x_0}$.
The lift of any path $\gamma : [0, 1] \to \X_0$ starting at $x_0$, with initial point $1_{x_0}$, is the path $u \mapstoo [\gamma|_{[0, u]}]$ 
where the restriction is reparametrised to have domain $[0, 1]$.
This follows directly from \eqref{261212.150022.821}.
Thus, this component consists precisely of the arrows of $\rm{H}_1^\rm{sc} (\X)$ with source $x_0$, and a loop lifts to a loop if and only if its homology class vanishes.
By the Hurewicz Theorem, this is the required covering.
It is regular, with $\Lambda_0$ acting by addition, and its universal property follows from the lifting criterion because every homomorphism to an abelian group kills the commutator subgroup.
The description \eqref{261212.150022.826} now follows from \eqref{261212.150022.811}.

\caps{Covering-space model.}
Any two points of $\tilde{\X}^\rm{ab}_{0}$, regarded as chain classes $[c_1], [c_2]$ with source $x_0$, determine the chain class $[c_2 - c_1]$ from $t([c_1])$ to $t([c_2])$.
Two pairs determine the same class precisely when they differ by the diagonal action of $\Lambda_0$.
This gives a bijection from the quotient onto $\rm{H}_1 (\X_0)$, which is a homeomorphism in the charts \eqref{261212.150022.821}.
Taking into account the contribution of the cycles in the complement of $\X_0$ gives \eqref{261212.150022.827}.
\end{proof}

\subsection{Differentiable Structures}
\label{261212.150022.828}

Suppose now that $\X$ is a manifold equipped with some differentiable structure.
It is natural to ask whether its first homology groupoid inherits a differentiable structure of the same kind, making it into a Lie groupoid over $\X$.
As we shall see, the construction is quite insensitive to the particular kind of differentiable structure under consideration.
We shall therefore adopt the following terminology.

\begin{definition}[differentiable manifolds]
\label{261214.123901.001}
By a \dfn{differentiable manifold} we shall mean a manifold of class $\rm{C}^\infty$, a real analytic manifold, or a complex manifold.
In each case, \dfn{differentiable maps} are understood to be of class $\rm{C}^\infty$, real analytic, or holomorphic, respectively.
We shall refer to the choice of category as the \dfn{regularity} of the manifold.
We denote by $\cal{O}_\X$ the sheaf of complex-valued functions on $\X$ of the corresponding regularity.

Likewise, by a \dfn{Lie groupoid} we shall mean a groupoid in any one of these categories of differentiable manifolds, for which the source and target maps are submersions.
Note that, by definition, a Lie groupoid is allowed to have a non-Hausdorff manifold of arrows.
\end{definition}

Thus, for example, if we work in the category of complex manifolds, all the structure maps are holomorphic and we speak of \textit{holomorphic Lie groupoids}.

The key observation is that the local coordinates \eqref{261212.150022.821} on the first homology groupoid are given simply by the two endpoints of a chain.
Thus, any differentiable structure on $\X$ gives us local differentiable coordinates on $\rm{H}_1 (\X)$.
Moreover, the expressions \eqref{261212.150022.822} for the groupoid operations in these coordinates are manifestly differentiable.
The very same observation applies to the fundamental groupoid.

\begin{theorem}[differentiable structures]
\label{261212.150022.829}
Let $\X$ be a differentiable manifold of dimension $n$.
Then each of the groupoids
\begin{eqn}
	\Pi_1 (\X)~, \qquad \rm{H}_1^\rm{sc} (\X)~, \qquad \rm{H}_1 (\X)
\end{eqn}
carries a natural Lie groupoid structure of the same regularity.
In each case, the manifold of arrows is Hausdorff of dimension $2n$ and the groupoid anchor map $(s, t)$ is a covering map of $\C_\X$ and a local isomorphism.
The comparison functor $\op{ab}$ is a local isomorphism onto the open and closed subgroupoid $\rm{H}_1^\rm{sc} (\X) \subset \rm{H}_1 (\X)$.
Every differentiable map $f : \X \to \Y$ induces differentiable functors $f_\ast$.
\end{theorem}

\begin{proof}
Consider the covering charts of \autoref{261216.185500.002} for the underlying topological manifold of $\X$.
In all three cases, the transition maps are simply the identity maps on open subsets of $\X \times \X$.
In particular, in these coordinates the comparison functor is locally the identity.
Thus, the charts give each space of arrows a unique differentiable structure for which $(s, t)$ is a local isomorphism.
The space of composable pairs is locally an open subset of $\X \times \X \times \X$ and composition is given by $(x_1, x_2, x_3) \mapsto (x_1, x_3)$.
The other structure maps are differentiable by \eqref{261212.150022.822}.
In the same coordinates the functor induced by a differentiable map $f : \X \to \Y$ is locally $f \times f$.
Finally, the source and target maps are locally the two projections of $\X \times \X$ onto $\X$.
Thus, both are submersions and the dimension assertion follows at once.
\end{proof}

\paragraph*{Abelianisation as a Lie groupoid}
In general, the abelianisation of a Lie groupoid in the category of groupoids in sets need not admit a Lie groupoid structure with the corresponding universal property in the differentiable category.
For a discussion of this problem and sufficient conditions for the existence of a smooth abelianisation, see \cite{Xiao2025}.

For the fundamental groupoid, however, there is no such difficulty.
Indeed, by \autoref{261212.150022.829}, the quotient functor
\begin{eqn}
	\Pi_1 (\X) \too \Pi_1 (\X)^\rm{ab} \cong \rm{H}_1^\rm{sc} (\X)
\end{eqn}
is a surjective local isomorphism.
Consequently, if a differentiable functor from $\Pi_1 (\X)$ to a Lie groupoid with abelian isotropy groups factors through this quotient as a functor of groupoids in sets, then the resulting functor is automatically differentiable.
This follows simply by composing with local inverses of the quotient map.
The same argument applies after restricting both groupoids to any open subset of $\X$, since such a restriction leaves the isotropy groups at the remaining points unchanged.

Thus, $\rm{H}_1^\rm{sc} (\X)$ is the abelianisation of $\Pi_1 (\X)$ also in the category of Lie groupoids, in each of the three regularities under consideration.
In particular, if $\X$ is connected, this abelianisation is precisely the first homology groupoid $\rm{H}_1 (\X)$.

\paragraph*{The covering-space models}
Let $\X_0$ be the connected component of $x_0 \in \X$, and put $\Gamma_0 \coleq \pi_1 (\X_0, x_0)$ and $\Lambda_0 \coleq \H_1 (\X_0; \ZZ)$.
For the fundamental groupoid we have the usual identification
\begin{eqn}
	\Pi_1 (\X_0) \cong \big( \tilde{\X}_0 \times \tilde{\X}_0 \big) \big/ \Gamma_0
\end{eqn}
where $\Gamma_0$ acts diagonally by deck transformations.
Indeed, two points of the universal cover determine a unique homotopy class of paths between them, and two such classes project to the same path class precisely when the two pairs differ by a simultaneous deck transformation.
Together with \eqref{261212.150022.827}, this gives covering-space models for both groupoids, component by component.
The groupoid operations are those of the gauge groupoid of the corresponding cover \cite{MoerdijkMrcun2003}, with addition in the extra discrete factor in \eqref{261212.150022.827}.
These identifications are local isomorphisms in the endpoint coordinates of \autoref{261212.150022.829}.

On the source fibres over $x_0$ the comparison functor is simply
\begin{eqn}
	\tilde{\X}_0 \too \tilde{\X}_0^\rm{ab} \injj \tilde{\X}_0^\rm{ab} \times \H_1 (\X \setminus \X_0; \ZZ)
\fullstop{,}
\end{eqn}
where the first map is the canonical projection and the second is the inclusion into the component of the identity.
In particular, $\pi_0 (s_\rm{H}^{-1} (x_0)) \cong \H_1 (\X \setminus \X_0; \ZZ)$, with $1_{x_0}$ corresponding to zero.
On the isotropy groups the comparison functor is the abelianisation $\Gamma_0 \too \Lambda_0$ followed by the inclusion $\Lambda_0 \inj \H_1 (\X; \ZZ)$.

\begin{proposition}[integration of the tangent Lie algebroid]
\label{261214.164501.001}
Let $\X$ be a differentiable manifold.
Then the Lie groupoids
\begin{eqn}
	\Pi_1 (\X)~, \qquad \rm{H}_1^\rm{sc} (\X)~, \qquad \rm{H}_1 (\X)
\end{eqn}
integrate the tangent Lie algebroid $\cal{T}_\X$.
The fundamental groupoid $\Pi_1 (\X)$ is its source-simply-connected integration.
\end{proposition}

\begin{proof}
In each case, the groupoid anchor map $(s, t)$ is a local isomorphism by \autoref{261212.150022.829}.
Thus, at every point $x \in \X$, its differential at the identity arrow $1_x$ restricts to an isomorphism
\begin{eqn}
	\d{t} : \ker (\d{s})_{1_x} \iso \T_x \X
\fullstop
\end{eqn}
This is precisely the Lie algebroid anchor and hence preserves the Lie brackets.
Finally, the source fibre of the fundamental groupoid $\Pi_1 (\X)$ at $x$ is the universal cover of the connected component of $\X$ containing $x$.
\end{proof}

\paragraph*{Finite differentiability}
The construction of the groupoids themselves involves no differentiation.
For $0 \leq k \leq \infty$, we shall call a groupoid in manifolds of class $\rm{C}^k$ whose source and target maps are submersions of class $\rm{C}^k$ a \dfn{groupoid of class} $\rm{C}^k$.
As for Lie groupoids, we allow the manifold of arrows to be non-Hausdorff.
For $k = 0$ we mean topological manifolds and continuous maps, with submersions understood as maps locally given by projections in product charts.
Thus, \autoref{261216.185500.002} gives groupoids of class $\rm{C}^0$.

\begin{proposition}[finite differentiability]
\label{261216.185500.003}
Let $\X$ be a manifold of class $\rm{C}^k$ of dimension $n$, where $0 \leq k \leq \infty$.
Then $\Pi_1 (\X)$, $\rm{H}_1^\rm{sc} (\X)$, and $\rm{H}_1 (\X)$ are canonically groupoids of class $\rm{C}^k$ with Hausdorff manifolds of arrows of dimension $2n$.
Their anchors are coverings of $\C_\X$ and local diffeomorphisms of class $\rm{C}^k$.
The comparison functor is a local diffeomorphism of class $\rm{C}^k$ onto $\rm{H}_1^\rm{sc} (\X)$, and maps of class $\rm{C}^k$ induce functors of class $\rm{C}^k$.
\end{proposition}

\begin{proof}
Pull back the $\rm{C}^k$ structure of $\X \times \X$ by the covering charts of \autoref{261216.185500.002}.
The structure maps in \eqref{261212.150022.822} are of class $\rm{C}^k$, the comparison functor is locally the identity, and the functor induced by $f$ is locally $f \times f$.
\end{proof}

\begin{example}[the punctured plane]
\label{261212.150022.830}
Let us use the covering-space model \eqref{261212.150022.827} to recover the description of $\rm{H}_1 (\CC^\times)$ given in the Introduction.
Let $\X = \CC^\times$ and choose $x_0 = 1$.
Since the fundamental group of $\CC^\times$ is abelian, its universal abelian cover is simply its universal cover
\begin{eqn}
	q^\rm{ab} : \CC \too \CC^\times
\qtext{sending}
	z \mapstoo e^z
\fullstop
\end{eqn}
Thus, by \eqref{261212.150022.827}, we have $\rm{H}_1 (\CC^\times) \cong (\CC \times \CC)/2 \pi i \ZZ$ 
where $2 \pi i \ZZ$ acts by simultaneous translation of the two coordinates.
Equivalently, writing $x_1 = e^{z_1}$, $x_2 = e^{z_2}$, and $w = z_2 - z_1$, we obtain
\begin{eqntag}
\label{261212.150022.831}
	\rm{H}_1 (\CC^\times) \cong \set[\big]{ (x_1, x_2, w) \in (\CC^\times)^2 \times \CC ~\big|~ e^w = x_2/x_1 }
\fullstop
\end{eqntag}
Here, $x_1, x_2$ are the source and target of the chain class $[c]$, respectively, and
\begin{eqn}
	w = \int_c \frac{\d{z}}{z}
\fullstop
\end{eqn}
In particular, the composition law is given by
\begin{eqn}
	(x_2, x_3, w_2) \circ (x_1, x_2, w_1) = (x_1, x_3, w_1 + w_2)
\fullstop
\qedhere
\end{eqn}
\end{example}

\begin{example}[the twice-punctured plane]
\label{261212.150022.832}
Let $\X = \CC \setminus \set{1, 2}$, and let $\gamma_1, \gamma_2$ be the usual generators of the fundamental group based at $0$, going once around $1, 2$, respectively.
Since $\pi_1 (\X, 0)$ is freely generated by $[\gamma_1], [\gamma_2]$, the commutator
\begin{eqn}
	\gamma \coleq \gamma_1 \circ \gamma_2 \circ \gamma_1^{-1} \circ \gamma_2^{-1}
\end{eqn}
represents a nontrivial isotropy arrow at $0$ in $\Pi_1 (\X)$.
On the other hand, $\op{ab} ([\gamma]) = 1_0$ in $\rm{H}_1 (\X)$.
In particular, the integral of every holomorphic one-form on $\X$ along $\gamma$ vanishes.
\end{example}

\subsection{Complex Analytic Structures}
\label{261212.150022.908}

Suppose now that $\X$ is a reduced complex analytic space, possibly singular.
Unless otherwise stated, we assume complex analytic spaces to be reduced, Hausdorff, and second-countable.
In the proof of \autoref{261212.150022.829} we obtained the differentiable structure on the space of arrows by varying the two endpoints independently.
The same construction works even when one or both endpoints are singular points of $\X$.

By a \dfn{complex analytic groupoid} we shall mean a groupoid in complex analytic spaces.
As in the case of Lie groupoids, we allow the space of arrows to be non-Hausdorff.
If the spaces of objects and arrows are complex manifolds and both the source and target maps are submersions, we recover the notion of a holomorphic Lie groupoid.

\begin{proposition}[complex analytic structure]
\label{261212.150022.909}
Let $\X$ be a reduced complex analytic space.
Then each of the groupoids
\begin{eqn}
	\Pi_1 (\X)~, \qquad \rm{H}_1^\rm{sc} (\X)~, \qquad \rm{H}_1 (\X)
\end{eqn}
carries a natural structure of a complex analytic groupoid.
In each case the space of arrows is Hausdorff and the groupoid anchor map $(s,t)$ is a covering map of $\C_\X$ and a local biholomorphism.
The comparison functor $\op{ab}$ is locally biholomorphic onto the open and closed subgroupoid $\rm{H}_1^\rm{sc} (\X)$.
Every holomorphic map of complex analytic spaces induces holomorphic functors.
\end{proposition}

\begin{proof}
Every point of $\X$ has a basis of contractible open neighbourhoods.
Indeed, locally we may embed $\X$ in a complex Euclidean space and take open stars in sufficiently fine subdivisions of a local triangulation, by the Triangulation Theorem for semianalytic sets \cite{Lojasiewicz1964}.
Thus, \autoref{261212.150022.820} applies.
Take the covering charts \eqref{261212.150022.821} over products of such neighbourhoods, and likewise for path classes as in the proof of \autoref{261216.185500.002}.
The transition maps are the identity on open subsets of $\X \times \X$.
Hence, the charts endow each space of arrows with a unique complex analytic structure for which the covering projection is locally biholomorphic.
The countability argument of \autoref{261216.185500.002} applies with coordinate balls replaced by contractible open sets.
In particular, the arrow space is second-countable.
In these coordinates, the space of composable pairs is locally an open subset of $\X \times \X \times \X$, and composition is given simply by
\begin{eqn}
	(x_1, x_2, x_3) \mapstoo (x_1, x_3)
\fullstop
\end{eqn}
Similarly, the identity section and inversion are holomorphic by \eqref{261212.150022.822}.
The comparison functor is locally the identity and the functor induced by a holomorphic map $f : \X \to \Y$ is locally the map $f \times f$.
\end{proof}

\begin{corollary}[Stein spaces]
\label{261217.112001.001}
If $\X$ is a reduced Stein space, the spaces of arrows of $\Pi_1 (\X)$, $\rm{H}_1^\rm{sc} (\X)$, and $\rm{H}_1 (\X)$ are Stein.
\end{corollary}

\begin{proof}
The components $\X_i$ of $\X$ are open and closed.
Consequently, $\C_\X = \bigcup_i \X_i \times \X_i$ is an open and closed complex subspace of the Stein space $\X \times \X$, hence is Stein.
By \autoref{261212.150022.909}, each of the three anchor maps is an unramified covering of $\C_\X$.
The assertion follows from Stein's covering theorem \cite{Stein1956}.
\end{proof}

\section{Integration of Closed One-Forms}
\label{261212.150022.855}

Let us return to the twice-punctured plane of \autoref{261212.150022.832}.
The integral of every holomorphic one-form along the commutator $\gamma$ vanishes because the two occurrences of each generator are traversed in opposite directions.
More generally, Stokes' Theorem tells us that the integral of a closed one-form along a piecewise $\rm{C}^1$ chain depends only on its homology class with fixed endpoints.

The arrows of $\rm{H}_1 (\X)$, however, are represented by \textit{continuous} singular chains.
We shall first explain how to integrate along such chains and then characterise the functions on the groupoid obtained in this way.

\subsection{Integration Along Continuous Paths and Chains}
\label{261214.182101.002}

Let $\X$ be a differentiable manifold and let $\omega$ be a complex-valued closed one-form on $\X$.
What information about $\omega$ do we retain if we know all its periods?
For example, replacing $\omega$ by $\omega + \d{f}$ leaves every period unchanged.
On the other hand, if $c$ is a piecewise $\rm{C}^1$ chain from $x_1$ to $x_2$, then
\begin{eqn}
	\int_c (\omega + \d{f}) = \int_c \omega + f(x_2) - f(x_1)
\fullstop
\end{eqn}
Thus, allowing the two endpoints of integration to vary, we can hope to recover $\omega$ itself.
In fact, it will suffice to know the integral in an arbitrarily small neighbourhood of the identity arrows.

Recall that every holomorphic one-form on a complex curve is closed.
In higher dimension this is no longer automatic.
For example, on $\CC^2$ the integral of $z_1\d{z_2}$ along the positively oriented boundary of the unit square in $\RR^2$ is $1$.

\paragraph*{Local primitives}
By the Poincaré Lemma, every point of $\X$ has an open neighbourhood $\U$ on which $\omega = \d{F}$ for some function $F$ of the same regularity.
Indeed, in a coordinate ball centred at $0$, writing $\omega = \sum_{j = 1}^n f_j(z) \d{z_j}$, put
\begin{eqntag}
\label{261214.182101.003}
	F(z) \coleq \int_0^1 \sum_{j = 1}^n z_j f_j(tz) \d{t}
\fullstop
\end{eqntag}
Using $\del_i f_j = \del_j f_i$ and differentiating under the integral sign, we obtain
\begin{eqn}
	\del_i F(z) = \int_0^1 \dv{}{t} \big( t f_i(tz) \big) \d{t} = f_i(z)
\fullstop
\end{eqn}
Any two primitives differ by a locally constant function.
This observation allows us to integrate $\omega$ along an arbitrary continuous path.

\paragraph*{Integration along a path}
Let $\gamma : [0, 1] \to \X$ be a continuous path.
Choose a subdivision $0 = t_0 < t_1 < \cdots < t_m = 1$ such that each subpath $\gamma|_{[t_{i - 1}, t_i]}$ lies in an open subset $\U_i$ on which $\omega$ admits a primitive $F_i$.
Put
\begin{eqntag}
\label{261214.182101.004}
	\int_\gamma \omega \coleq \sum_{i = 1}^m \big( F_i(\gamma(t_i)) - F_i(\gamma(t_{i - 1})) \big)
\fullstop
\end{eqntag}
This expression is unchanged under refinement of the subdivision and under a change of primitive on any of the subpaths.
It therefore depends only on $\gamma$ and $\omega$, and agrees with the usual integral whenever $\gamma$ is piecewise $\rm{C}^1$.

Extending by linearity, we obtain the integral along any singular $1$-chain in $\X$.
Moreover, the integral along the boundary of a singular $2$-simplex vanishes.
Indeed, subdivide the simplex so that the image of each of the resulting simplices lies in the domain of a single primitive.
The values of this primitive at the three vertices cancel in pairs.
Adding the resulting identities, the integrals along all the internal edges cancel as well.
Thus, the integral depends only on the homology class of the chain with its endpoints fixed.

\begin{definition}[integral of a closed one-form]
\label{261214.182101.005}
Let $\omega$ be a closed one-form on $\X$.
By the \dfn{integral} of $\omega$ we mean the function
\begin{eqntag}
\label{261214.182101.006}
	Z_\omega : \rm{H}_1 (\X) \too \CC
\qtext{given by}
	[c] \mapstoo \int_c \omega
\fullstop
\end{eqntag}
\end{definition}

For every $h \in \H_1 (\X; \ZZ)$, the value $Z_\omega(h_x)$ is independent of $x$, even if $h$ is represented by a cycle in a different component of $\X$.
Thus, restricting $Z_\omega$ to any isotropy group gives the usual \dfn{period homomorphism}
\begin{eqn}
	\op{Per} \omega : \H_1 (\X; \ZZ) \too \CC
\qtext{given by}
	h \mapstoo Z_\omega(h_x)
\fullstop
\end{eqn}
We call its image $\Lambda_\omega \subset \CC$ the \dfn{period subgroup} of $\omega$.

We denote the space of closed one-forms on $\X$ by
\begin{eqn}
	\Omega^1_\rm{cl} (\X) \coleq \ker\big( \d : \Omega^1 (\X) \too \Omega^2 (\X) \big)
\fullstop{,}
\end{eqn}
where $\Omega^k (\X)$ denotes the space of global differentiable $k$-forms on $\X$.

\subsection{Integration and Differentiation}
\label{261214.182101.009}

How can we tell whether a given function $Z : \rm{H}_1 (\X) \to \CC$ arises by integration of a closed one-form?
If $Z$ is the integral of a closed one-form, then it is additive under composition, since composition is addition of chains. Thus,
\begin{eqntag}
\label{261215.104051.001}
	Z(a_2 \circ a_1) = Z(a_1) + Z(a_2)
\fullstop
\end{eqntag}
We call a function satisfying \eqref{261215.104051.001} for every pair of composable arrows an \dfn{additive function}, or a \dfn{groupoid $1$-cocycle}.
For $Z$ to arise by integration, its value on a cycle must also be independent of the basepoint; i.e.,
\begin{eqntag}
\label{261214.182101.007}
	Z(h_x) = Z(h_y)
\qqtext{for all}
	x, y \in \X~, \quad h \in \H_1 (\X; \ZZ)
\fullstop
\end{eqntag}

\begin{lemma}[independence of the basepoint]
\label{261216.144921.002}
If $\X$ is path-connected, every additive function on $\rm{H}_1 (\X)$ satisfies \eqref{261214.182101.007}.
\end{lemma}

\begin{proof}
Let $Z$ be additive, let $x,y \in \X$, and choose an arrow $a : x \to y$.
For every $h \in \H_1 (\X; \ZZ)$ we have $h_y \circ a = a \circ h_x$ by \eqref{261212.150022.805}.
Applying $Z$ to both sides and cancelling $Z(a)$ gives the assertion.
\end{proof}

\enlargethispage{\baselineskip}

\begin{example}[dependence on the basepoint]
\label{261215.104051.004}
Let $\X$ be the disjoint union of a circle and a real line, and let $h$ be the class of one positive circuit of the circle.
Define $Z$ to be zero on all arrows with endpoints on the circle.
Every arrow with endpoints on the line can be written uniquely as $[\gamma] + nh$, where $\gamma$ is a path on the line with the given endpoints and $n \in \ZZ$.
Put $Z([\gamma] + nh) \coleq n$.
Then $Z$ is locally constant and additive, but $Z(h_x) = 0$ on the circle and $Z(h_y) = 1$ on the line.
In particular, $Z$ vanishes on every path class and yet is nonzero.
No integral along chains can have this property.
\end{example}

We write $\Z^1_\rm{diff}$ for the space of differentiable complex-valued additive functions on the indicated groupoid and $\Z^1_{\rm{diff},\rm{c}}$ for the subspace satisfying \eqref{261214.182101.007}.
We use $\rm{hol}$ in place of $\rm{diff}$ when specifying holomorphicity.

\begin{theorem}[integration and differentiation]
\label{261214.182101.010}
Let $\X$ be a differentiable manifold.
A differentiable function $Z : \rm{H}_1 (\X) \to \CC$ arises by integration of a closed one-form $\omega$ if and only if it is additive under composition and satisfies \eqref{261214.182101.007}.
In this case $\omega$ is unique.
More precisely, integration and restriction give canonical linear isomorphisms
\begin{eqn}
	\Omega^1_\rm{cl} (\X) \iso \Z^1_{\rm{diff},\rm{c}} (\rm{H}_1 (\X)) \iso \Z^1_\rm{diff} (\rm{H}_1^\rm{sc} (\X))
\fullstop
\end{eqn}
For every differentiable function $f : \X \to \CC$, we have $Z_{\d{f}} = f \circ t - f \circ s$.

The inverse to integration is differentiation at the identity arrows along the source fibres.
More precisely, for every closed one-form $\omega$ of the corresponding regularity, we have
\begin{eqntag}
\label{261214.182101.011}
	\d{Z_\omega} = t^\ast \omega - s^\ast \omega
\fullstop
\end{eqntag}
\end{theorem}

\vspace{-2pt}

\begin{proof}
\caps{Differentiability.}
Let $c$ be a chain from $x_1$ to $x_2$.
Choose the neighbourhoods $\U_1, \U_2$ of \eqref{261212.150022.821} sufficiently small that $\omega$ admits primitives $F_1, F_2$ on them, respectively.
Moving the endpoints of $c$ to $y_1, y_2$ in these neighbourhoods, we obtain
\vspace{-2pt}
\begin{eqn}
	Z_\omega([c_{y_1,y_2}]) = Z_\omega([c]) + F_2(y_2) - F_2(x_2) - F_1(y_1) + F_1(x_1)
\fullstop
\end{eqn}
Thus, $Z_\omega$ is differentiable, and differentiation gives \eqref{261214.182101.011}.
For an exact form the contributions from the intermediate points cancel, giving the formula for $Z_{\d{f}}$.

\vspace{-2pt}

\caps{Recovery of local primitives.}
Conversely, let $Z$ be a differentiable additive function on $\rm{H}_1^\rm{sc} (\X)$.
Choose a coordinate ball $\U \subset \X$.
For $x, y \in \U$, denote by $a_\U(x,y)$ the homology class in $\X$ of any path in $\U$ from $x$ to $y$.
Fix $x_0 \in \U$ and put
\vspace{-3pt}
\begin{eqn}
	F_\U(x) \coleq Z \big( a_\U(x_0,x) \big)
\fullstop
\vspace{-3pt}
\end{eqn}
This is a differentiable function on $\U$ and the cocycle identity gives
\vspace{-3pt}
\begin{eqn}
	Z \big( a_\U(x,y) \big) = F_\U(y) - F_\U(x)
\vspace{-3pt}
\fullstop
\end{eqn}
On the intersection of two such neighbourhoods we may use the same path between any two sufficiently close points.
Thus, the two functions differ by a locally constant function, so their differentials agree on overlaps and define a closed one-form $\omega$ on $\X$.
By subdivision of paths, $Z = Z_\omega$ on $\rm{H}_1^\rm{sc} (\X)$.
Since $Z_\omega$ satisfies \eqref{261214.182101.007}, it is the unique additive extension of $Z$ with this property by \autoref{261217.131501.001}.

Conversely, starting with $Z_\omega$, we recover on $\U$ any given primitive up to a constant.
Keeping $x$ fixed and differentiating with respect to $y$ at $y = x$ gives
\begin{eqn}
	\omega_x(v) = (\d{Z_\omega})_{1_x} \big( (\d{t}|_{\ker \d{s}})^{-1} v \big)~, \qquad v \in \T_x \X
\fullstop
\qedhere
\end{eqn}
\end{proof}

\vspace{-5pt}
\enlargethispage{2\baselineskip}

\begin{corollary}[integration on a connected manifold]
\label{261215.104051.005}
Let $\X$ be a connected differentiable manifold.
Then integration induces a canonical linear isomorphism
\begin{eqn}
	\Omega^1_\rm{cl} (\X) \iso \Z^1_\rm{diff} (\rm{H}_1 (\X))
\qtext{sending}
	\omega \mapstoo Z_\omega
\fullstop
\end{eqn}
Thus, every additive function of the given regularity is the integral of a unique closed one-form of the same regularity.
Moreover, this map is natural in $\X$: if $f : \X \to \Y$ is a differentiable map, then
\begin{eqn}
	Z_{f^\ast \omega} = Z_\omega \circ f_\ast
\fullstop
\end{eqn}
\end{corollary}

\begin{proof}
The connected manifold $\X$ is path-connected, so every additive function satisfies \eqref{261214.182101.007} by \autoref{261216.144921.002}.
Now apply \autoref{261214.182101.010}.
For a differentiable map $f : \X \to \Y$, the pullbacks of local primitives of $\omega$ on $\Y$ are local primitives of $f^\ast \omega$ on $\X$.
\end{proof}

\paragraph*{The fundamental groupoid}
Let $\omega$ be a closed one-form on a differentiable manifold $\X$.
Pulling back along the comparison functor \eqref{261212.150022.808}, we obtain the following function on the fundamental groupoid
\begin{eqn}
	\tilde{Z}_\omega \coleq \op{ab}^\ast Z_\omega : \Pi_1 (\X) \too \CC
\qtext{given by}
	[\gamma] \mapstoo \int_\gamma \omega
\fullstop
\end{eqn}
On the isotropy group at $x_0$ it is the composition
\begin{eqn}
	\pi_1 (\X_0, x_0) \too \H_1 (\X_0; \ZZ) \injj \H_1 (\X; \ZZ) \xrightarrow{\ \op{Per} \omega\ } \CC
\fullstop{,}
\end{eqn}
where $\X_0$ is the connected component of $x_0$.
In particular, its kernel contains the commutator subgroup of every isotropy group.

Conversely, let $\tilde{Z}$ be any differentiable additive function on $\Pi_1 (\X)$.
Since $\CC$ is abelian, $\tilde{Z}$ factors uniquely through the image $\rm{H}_1^\rm{sc} (\X)$ of the comparison functor by \autoref{261212.150022.809}.
The resulting function is differentiable since the comparison functor is a local isomorphism onto its image by \autoref{261212.150022.829}.
We may therefore apply \autoref{261214.182101.010} directly to this function, even when $\X$ is disconnected.
In summary, we have the following.

\begin{corollary}[integration on the fundamental groupoid]
\label{261217.174200.002}
Let $\X$ be a differentiable manifold, possibly disconnected.
Every differentiable additive function on $\Pi_1 (\X)$ is given by integration of a unique closed one-form on $\X$.
More precisely, integration and pullback along the comparison functor give canonical linear isomorphisms
\begin{eqn}
	\Omega^1_\rm{cl} (\X) \iso \Z^1_{\rm{diff},\rm{c}} (\rm{H}_1 (\X))
	\xrightarrow{\ \op{ab}^\ast\ } \Z^1_\rm{diff} (\Pi_1 (\X))
\fullstop
\end{eqn}
\end{corollary}

For finitely differentiable manifolds, the analogue of \autoref{261214.182101.010} is most naturally formulated in terms of local primitives.

\clearpage
\enlargethispage{20pt}
\mbox{}
\vspace{-30pt}

\begin{proposition}[integrals of class $\rm{C}^k$]
\label{261216.185500.006}
Let $\X$ be a $\rm{C}^k$ manifold, $1 \leq k \leq \infty$.
Integration gives a bijection between one-forms admitting local primitives of class $\rm{C}^k$ and additive functions of class $\rm{C}^k$ on $\rm{H}_1 (\X)$ satisfying \eqref{261214.182101.007}.
For $k \geq 2$ the one-forms in question are exactly the closed $\rm{C}^{k-1}$ one-forms.
For $k = 1$ they are exactly the continuous one-forms whose integrals around piecewise $\rm{C}^1$ loops in sufficiently small coordinate balls vanish.
\end{proposition}

\begin{proof}
In the endpoint charts of \autoref{261216.185500.003}, a local primitive of class $\rm{C}^k$ gives an integral of class $\rm{C}^k$ by the same difference formula as in \autoref{261214.182101.010}.
Conversely, fixing one endpoint recovers a primitive of class $\rm{C}^k$ on each coordinate ball.
As in the proof of \autoref{261214.182101.010}, these primitives differ by locally constant functions on overlaps, and \eqref{261214.182101.007} determines the extension from paths to chains.
Their differentials give a one-form of class $\rm{C}^{k-1}$ which is closed when $k \geq 2$.
For a closed one-form of class $\rm{C}^{k-1}$ with $k \geq 2$, formula \eqref{261214.182101.003} gives a primitive of class $\rm{C}^k$ since its first partial derivatives are the coefficients of the form.
For $k = 1$, a primitive implies vanishing of the integrals around small loops.
Conversely, if these integrals vanish, integration from a fixed point in a sufficiently small ball is independent of the path.
Taking increments along coordinate segments shows that the resulting function has the given continuous first partial derivatives.
\end{proof}

\vspace{-10pt}

\subsection{Periods}
\label{261214.182101.012}

Let $\X$ be a differentiable manifold and let $\omega \in \Omega^1_\rm{cl} (\X)$.
Fix two points $x_1, x_2$ in the same connected component of $\X$ and a chain $c_0$ from $x_1$ to $x_2$.
Every other such chain differs from $c_0$ by a cycle.
Thus, once we know the integral along $c_0$, we obtain all the other possible values of the integral between $x_1$ and $x_2$ simply by adding the periods of $\omega$.

For example, on $\CC^\times$ with $\omega = \d{z}/z$, these values are precisely the logarithms of $x_2/x_1$ by \eqref{261212.150022.831}.
In general, $\Lambda_\omega$ need not be discrete.
On the twice-punctured plane of \autoref{261212.150022.832}, a differential with residues $1$ and $\sqrt{2}$ at the two punctures has period subgroup $2\pi i (\ZZ + \sqrt{2}\ZZ)$.

Let us examine more closely how the periods of $\omega$ enter the picture.
For $h \in \H_1 (\X; \ZZ)$, denote translation by $h$ on the space of arrows by $T_h$.
By \eqref{261212.150022.805}, translating an arrow by $h$ amounts to composing it with the corresponding isotropy arrow.
By additivity,
\vspace{-5pt}
\begin{eqn}
	T_h^\ast Z_\omega = Z_\omega + \op{Per}\omega(h)
\qqtext{and hence}
	T_h^\ast \d{Z_\omega} = \d{Z_\omega}
\fullstop
\vspace{-5pt}
\end{eqn}
In particular, a translation preserves the integral itself precisely when the corresponding period vanishes.

Now fix the source $x_0$ and allow the target to vary.
By \eqref{261214.182101.011}, the restriction of $\d{Z_\omega}$ to this source fibre is simply $t^\ast\omega$.
Recall from \autoref{261212.150022.825} that the component of $1_{x_0}$ in this fibre is the universal abelian cover of the component $\X_0$ of $x_0$.
Its deck transformations are precisely the translations by classes in $\H_1 (\X_0; \ZZ)$.
We can therefore read off from the translation formula when the primitive so obtained descends to $\X_0$.
Let us summarise these observations.

\begin{proposition}[integrals and periods]
\label{261217.174200.003}
Let $\omega$ be a closed one-form on a differentiable manifold $\X$.
For any arrow $a : x_1 \to x_2$ we have
\begin{eqn}
	Z_\omega \big( \rm{H}_1 (\X)(x_1,x_2) \big) = Z_\omega(a) + \Lambda_\omega
\fullstop
\end{eqn}
Every nonempty fibre of this restriction of $Z_\omega$ is a torsor for $\ker (\op{Per}\omega)$.

On the universal abelian cover of the component $\X_0$ of $x_0$, the restriction of $Z_\omega$ is the unique primitive of $t^\ast\omega$ vanishing at $1_{x_0}$.
It descends to $\X_0$ if and only if all periods of $\omega$ in $\X_0$ vanish.
\end{proposition}

\paragraph*{Local coordinates}
Suppose now that $\X$ is a complex manifold of dimension one.
In the local coordinates \eqref{261212.150022.821}, an arrow is specified by its two endpoints.
Let us keep the source fixed and try to use the integral of $\omega$ in place of the target coordinate.
At an arrow $a : x \to y$, the derivative of the integral with respect to the target is $\omega_y$ by \eqref{261214.182101.011}.
Likewise, if we keep the target fixed, the derivative with respect to the source is $-\omega_x$.
The holomorphic inverse function theorem therefore gives the following.

\begin{corollary}[local coordinates given by integration]
\label{261217.174200.004}
Let $\omega$ be a holomorphic one-form on a complex manifold $\X$ of dimension one.
At an arrow $a : x \to y$ of $\rm{H}_1 (\X)$, the map $(s,Z_\omega)$ is locally biholomorphic if and only if $\omega_y \neq 0$, and $(t,Z_\omega)$ is locally biholomorphic if and only if $\omega_x \neq 0$.
In particular, if $\omega$ is nowhere vanishing, both maps are local biholomorphisms to $\X \times \CC$.
\end{corollary}

\paragraph*{Disconnected manifolds}
Let us return to the example of the disjoint union of a circle and a line (\autoref{261215.104051.004}).
There, the additive function $Z$ vanished on every path class.
Yet if $h$ was the class of one positive circuit of the circle, we had $Z(h_x) = 1$ for every point $x$ on the line.
Let us see how much freedom we have in general if we drop \eqref{261214.182101.007}.

Let $\X$ be a differentiable manifold with connected components $\X_i$, and let $Z$ be a differentiable additive function on $\rm{H}_1 (\X)$.
By \autoref{261214.182101.010}, its restriction to $\rm{H}_1^\rm{sc} (\X)$ determines a unique closed one-form $\omega$ whose integral agrees with $Z$ on every path class.
Put $W = Z-Z_\omega$.
For endpoints in $\X_i$, write an arrow as $[c_i]+h$ using \eqref{261212.150022.811}, where $c_i$ is a chain in $\X_i$.
Then
\begin{eqn}
	W([c_i]+h) = W(h_x)
\qtext{where}
	x = s([c_i])~, \qquad h \in \H_1 (\X \setminus \X_i; \ZZ)
\fullstop
\end{eqn}
Indeed, $W([c_i])=0$, so the equality follows from \eqref{261212.150022.805}.
Applying $W$ to $h_y \circ a = a \circ h_x$ for an arrow $a : x \to y$ in $\X_i$, we see that $W(h_x)$ is independent of the choice of $x$ within $\X_i$.
It therefore defines a homomorphism $\chi_i$ on $\H_1 (\X \setminus \X_i; \ZZ)$.

Conversely, we may choose these homomorphisms independently for each $i$.
Adding $\chi_i(h)$ to $Z_\omega([c_i]+h)$ preserves additivity, since composition adds the classes in the second factor of \eqref{261212.150022.811}.
Since this factor is discrete, the term $\chi_i(h)$ is locally constant.
In particular, differentiation at the identity arrows along the source fibres recovers $\omega$ even when $Z$ does not arise by integration.
We have thus proved the following.

\begin{proposition}[additive functions on a disconnected manifold]
\label{261217.174200.005}
Let $\X$ be a differentiable manifold with connected components $\X_i$.
There is a canonical linear isomorphism
\begin{eqn}
	\Z^1_\rm{diff} (\rm{H}_1 (\X))
	\cong \Omega^1_\rm{cl} (\X) \oplus
	\prod_i \Hom \big( \H_1 (\X \setminus \X_i; \ZZ), \CC \big)
\fullstop
\end{eqn}
In the decomposition \eqref{261212.150022.811}, the function corresponding to $(\omega,(\chi_i)_i)$ is given by
\begin{eqn}
	Z([c_i]+h) = Z_\omega([c_i]+h) + \chi_i(h)
\fullstop
\end{eqn}
Under this isomorphism, differentiation at the identity arrows along the source fibres is the projection onto the first summand.
In particular, $Z$ arises by integration if and only if every $\chi_i$ vanishes.
\end{proposition}

\paragraph*{Prescription of periods}
Let us now consider the converse problem of prescribing the periods of a closed one-form.
The first observation is that two closed one-forms have the same periods precisely when their difference is exact.
Indeed, if all the periods of a closed one-form vanish, integration from a fixed point in each component gives a global primitive.
Thus, to determine which homomorphisms $\H_1 (\X; \ZZ) \to \CC$ occur as period homomorphisms, we may work modulo exact one-forms.
On the groupoid this amounts to considering integrals modulo functions of the form $f \circ t - f \circ s$.

\begin{corollary}[prescription of periods]
\label{261212.150022.871}
Let $\X$ be a differentiable manifold.
Modulo $f \circ t - f \circ s$ for differentiable $f$, restriction to isotropy identifies the space of integrals $Z_\omega$ with
\begin{eqn}
	\ker\big( \H^1 (\X; \CC) \too \H^1 (\X, \cal{O}_\X) \big) \subset \Hom (\H_1 (\X; \ZZ), \CC)
\fullstop
\end{eqn}
In particular, if $\X$ is a $\rm{C}^\infty$ manifold, a real analytic manifold, or a Stein manifold, every homomorphism $\H_1 (\X; \ZZ) \to \CC$ is the period homomorphism of a closed one-form of the corresponding regularity.
Likewise, on a manifold of class $\rm{C}^k$, $1 \leq k \leq \infty$, every period character is realised by a one-form admitting local primitives of class $\rm{C}^k$.
\end{corollary}

\begin{proof}
By the Poincaré Lemma, the sheaf $\Omega^1_{\X,\rm{cl}}$ of closed one-forms fits into a short exact sequence
\begin{eqn}
	0 \too \underline{\CC} \too \cal{O}_\X \xrightarrow{\ \d\ } \Omega^1_{\X,\rm{cl}} \too 0
\end{eqn}
and hence we obtain an exact sequence
\begin{eqn}
	\cal{O}_\X(\X) \xrightarrow{\ \d\ } \Omega^1_\rm{cl} (\X) \too \H^1(\X; \CC) \too \H^1(\X,\cal{O}_\X)
\fullstop
\end{eqn}
Here we have used local contractibility and paracompactness to identify sheaf cohomology with constant coefficients with singular cohomology.
The connecting homomorphism sends $\omega$ to the class of its torsor of local primitives.
Continuing a primitive along a loop adds precisely the integral \eqref{261214.182101.004} around that loop, so this class corresponds to $\op{Per}\omega$.
Now apply \autoref{261214.182101.010}.

It remains to observe that $\H^1 (\X, \cal{O}_\X) = 0$ in each of the three cases.
For $\rm{C}^\infty$ manifolds this follows from partitions of unity, and for Stein manifolds from Cartan's Theorem~B.
In the real analytic case, Grauert's embedding theorem \cite[Theorem~3]{Grauert1958} allows us to realise $\X$ as a closed real analytic submanifold of a Euclidean space.
Cartan's Theorem~B \cite[Théorème~3~(B)]{Cartan1957} gives the vanishing for the sheaf of real-valued real analytic functions, and hence also for $\cal{O}_\X$ by taking real and imaginary parts.

For finite $k$, use the same exact sequence with functions of class $\rm{C}^k$ and one-forms admitting local primitives of class $\rm{C}^k$ as in \autoref{261216.185500.006}.
Partitions of unity of class $\rm{C}^k$ give the required vanishing.
\end{proof}

\subsection{Integration on Topological Spaces}
\label{261216.185500.007}

Let $\X$ be a locally path-connected Hausdorff space that is semilocally simply connected in homology.
What plays the role of a closed one-form on $\X$?
Observe that the definition of the integral \eqref{261214.182101.004} involves only local primitives and their differences.
Let $\cal{O}_\X$ be the sheaf of continuous functions on $\X$ and put
\begin{eqntag}
\label{261214.182101.008}
	\cal{P}^1_\X \coleq \cal{O}_\X / \underline{\CC}~
\qqtext{and}
	\rm{P}^1 (\X) \coleq \H^0 (\X, \cal{P}^1_\X)
\fullstop
\end{eqntag}
Here, $\underline{\CC}$ is the sheaf of locally constant functions.
A section $\omega \in \rm{P}^1 (\X)$ is given by continuous functions $F_i$ on the members of an open cover $(\U_i)$ of $\X$ such that $F_i - F_j$ is locally constant on every overlap.
The very same formula \eqref{261214.182101.004} therefore defines an integral along every continuous path in $\X$.
By linearity and subdivision as above, \eqref{261214.182101.006} defines the integral $Z_\omega$ on $\rm{H}_1 (\X)$ for every such section.
We call $\omega$ a \dfn{continuous closed one-form}, the complex-valued analogue of a closed one-form in the sense of Farber and Sch\"utz \cite[Definition~4.1]{FarberSchutz2008}.

We call the $F_i$ \dfn{local primitives} of $\omega$ and denote the quotient map by 
\begin{eqn}
	D : \cal{O}_\X \to \cal{P}^1_\X
\fullstop
\end{eqn}
Notice that we take the quotient of sheaves \textit{before} taking global sections.
In particular, $\omega$ need not have a global primitive.
When a global primitive $f$ does exist, we have $\omega = Df$, and \eqref{261214.182101.004} gives
\begin{eqn}
	Z_{Df} = f \circ t - f \circ s
\fullstop
\end{eqn}
In particular, every period of $Df$ vanishes.
Just as for differentiable manifolds, the obstruction to finding a global primitive is measured by the connecting homomorphism of the short exact sequence
\begin{eqn}
	0 \too \underline{\CC} \too \cal{O}_\X \xrightarrow{\ D\ } \cal{P}^1_\X \too 0
\fullstop
\end{eqn}

\clearpage

\begin{proposition}[integration and local primitives]
\label{261216.185500.008}
Let $\X$ be a locally path-connected Hausdorff space that is semilocally simply connected in homology.
A continuous function on $\rm{H}_1 (\X)$ arises by integration of a unique continuous closed one-form if and only if it is additive and satisfies \eqref{261214.182101.007}.
More precisely, integration and restriction give canonical linear isomorphisms
\begin{eqn}
	\rm{P}^1 (\X) \iso \Z^1_{\rm{cont},\rm{c}} (\rm{H}_1 (\X)) \iso \Z^1_\rm{cont} (\rm{H}_1^\rm{sc} (\X))
\fullstop
\end{eqn}
Here $\rm{cont}$ denotes continuity.

The kernel of the period map
\begin{eqn}
    \rm{P}^1 (\X) \too \Hom (\H_1 (\X; \ZZ), \CC)
\end{eqn}
consists precisely of the forms $Df$ for continuous functions $f$ on $\X$.
If $\X$ is paracompact, the period map is surjective.
\end{proposition}

\begin{proof}
In a chart \eqref{261212.150022.821}, moving either endpoint adds the difference of two values of a continuous primitive, so the integral is continuous.
Conversely, take a continuous additive function $Z$ on $\rm{H}_1^\rm{sc} (\X)$.
Cover $\X$ by path-connected open sets $\U$ in which every loop is nullhomologous in $\X$.
Fix $x_0 \in \U$ and set $F_\U(x) \coleq Z(a_\U(x_0,x))$, where $a_\U(x_0,x)$ is the class in $\X$ of any path in $\U$ from $x_0$ to $x$.
This function is continuous by the very definition of the covering charts.
By additivity its increments give $Z$ on paths in $\U$.
Hence the $F_\U$ differ by locally constant functions on overlaps, and subdivision recovers $Z$ on every path class.
As in the proof of \autoref{261214.182101.010}, the extension to chains is determined by \eqref{261214.182101.007}.
The local primitives are determined up to locally constant functions, which proves uniqueness.

If all periods of $\omega$ vanish, integration from a fixed point in each component gives a well-defined function $f$ on $\X$.
Locally, $f$ differs from a continuous primitive by a constant, so $f$ is continuous and $\omega = Df$.

Suppose now that $\X$ is paracompact.
Let $\chi : \H_1 (\X; \ZZ) \to \CC$ be a homomorphism.
We work on each component $\X_0$ separately.
By \autoref{261212.150022.825}, the universal abelian cover $q : \tilde{\X}_0^\rm{ab} \to \X_0$ exists.
We seek a continuous function $F$ on this cover satisfying
\begin{eqn}
    F(a+h) = F(a) + \chi(h)
\qtext{for all}
    h \in \H_1 (\X_0; \ZZ)
\fullstop
\end{eqn}
Choose an open cover of $\X_0$ by evenly covered sets $\U_i$ and a section $\sigma_i$ of $q$ over each $\U_i$.
On $q^{-1}(\U_i)$, define a continuous function $F_i$ by
\begin{eqn}
    F_i(\sigma_i(x)+h) \coleq \chi(h)
\fullstop
\end{eqn}
Each $F_i$ satisfies the required transformation law.
Now choose a partition of unity $(\rho_i)$ subordinate to this open cover and put
\begin{eqn}
    F \coleq \sum_i (\rho_i \circ q) F_i
\fullstop
\end{eqn}
Here, each summand is understood to be extended by zero outside $q^{-1}(\U_i)$.
Since the functions $\rho_i \circ q$ are invariant under deck transformations and sum to one, $F$ satisfies the same transformation law.

The functions $F \circ \sigma_i$ differ by locally constant functions on overlaps and hence define a continuous closed one-form on $\X_0$.
A loop of class $h$ lifts to a path from $a$ to $a+h$, so the integral around it is $F(a+h)-F(a) = \chi(h)$.
This proves surjectivity (cf.~\cite[Lemma~4.3]{FarberSchutz2008} for a related result with real coefficients).
\end{proof}

\subsection{Integration on Complex Analytic Spaces}
\label{261214.191904.001}

The description by local primitives allows us to integrate along paths through singular points of a complex analytic space $\X$.
Recall that when $\X$ is a complex manifold, the holomorphic Poincaré Lemma gives a canonical isomorphism
\begin{eqn}
	\cal{O}_\X / \underline{\CC} \iso \ker \big( \d : \Omega^1_\X \too \Omega^2_\X \big)
\qtext{sending}
	[F] \mapstoo \d{F}
\fullstop
\end{eqn}
Just as in \eqref{261214.182101.008}, the sheaf on the left describes local primitives up to locally constant functions, now with $\cal{O}_\X$ the sheaf of holomorphic functions.
It makes sense on any complex analytic space.
Furthermore, the formula \eqref{261214.182101.004} for the integral along a continuous path in $\X$ involves only local representatives of a section of this sheaf.
Thus, we may integrate such a section even along a path lying entirely in the singular locus of $\X$.
By subdivision, as in \ref{261214.182101.002}, the integral depends only on the homology class of the chain with fixed endpoints.
We write $Z_\omega : \rm{H}_1 (\X) \to \CC$ for the integral of a section $\omega$ of $\cal{O}_\X / \underline{\CC}$.

\begin{proposition}[integration on a complex analytic space]
\label{261212.150022.910}
For any reduced complex analytic space $\X$, integration and restriction induce canonical isomorphisms
\begin{eqn}
	\H^0 (\X, \cal{O}_\X / \underline{\CC}) \iso \Z^1_{\rm{hol},\rm{c}} (\rm{H}_1 (\X)) \iso \Z^1_\rm{hol} (\rm{H}_1^\rm{sc} (\X))
\fullstop{,}
\end{eqn}
where the subscript $\rm{c}$ denotes condition \eqref{261214.182101.007}.
Modulo functions of the form $f \circ t - f \circ s$ with $f$ holomorphic, taking periods identifies these spaces with
\begin{eqn}
	\ker\big( \H^1 (\X; \CC) \too \H^1 (\X, \cal{O}_\X) \big) \subset \Hom (\H_1 (\X; \ZZ), \CC)
\fullstop
\end{eqn}
If $\X$ is Stein, every homomorphism $\H_1 (\X; \ZZ) \to \CC$ is realised by such a section.
\end{proposition}

\begin{proof}
By \autoref{261212.150022.909}, the anchor map $(s,t)$ is a local biholomorphism.
We need only check that the correspondence of \autoref{261216.185500.008} for the underlying topological space preserves holomorphicity in both directions.
Let $\U \subset \X$ be a contractible open subset and denote by $a_\U(x_1, x_2)$ the homology class of any path in $\U$ from $x_1$ to $x_2$.
If $F_\U$ is a holomorphic primitive on $\U$, then
\begin{eqn}
	Z_\omega \big( a_\U(x_1, x_2) \big) = F_\U(x_2) - F_\U(x_1)
\fullstop
\end{eqn}
More generally, if $[c]$ is a chain class from $x_1$ to $x_2$, choose local primitives $F_1, F_2$ about $x_1, x_2$, respectively.
In the chart \eqref{261212.150022.821}, we have
\begin{eqn}
	Z_\omega([c_{y_1,y_2}]) = Z_\omega([c]) + F_2(y_2) - F_2(x_2) - F_1(y_1) + F_1(x_1)
\fullstop
\end{eqn}
In particular, $Z_\omega$ is holomorphic.

Conversely, given a holomorphic additive function $Z$ on $\rm{H}_1^\rm{sc} (\X)$, choose $x_0 \in \U$ and put
\begin{eqn}
	F_\U(x) \coleq Z \big( a_\U(x_0, x) \big)
\fullstop
\end{eqn}
Since $a_\U$ is a local inverse of $(s,t)$, this is a holomorphic function on $\U$.
Changing $x_0$ changes $F_\U$ by a constant.
By additivity, the resulting functions differ by locally constant functions on overlaps.
They therefore define a global section of $\cal{O}_\X / \underline{\CC}$.
By subdivision its integral agrees with $Z$ on all path classes.
By \autoref{261217.131501.001}, its integral is the unique additive extension of $Z$ satisfying \eqref{261214.182101.007}.

\enlargethispage{\baselineskip}

The connecting homomorphism of the short exact sequence
\begin{eqn}
	0 \too \underline{\CC} \too \cal{O}_\X \too \cal{O}_\X/\underline{\CC} \too 0
\end{eqn}
takes a system of local primitives to its period class, exactly as in the proof of \autoref{261212.150022.871}.
Here sheaf cohomology with constant coefficients agrees with singular cohomology by local contractibility and paracompactness.
Exactness gives the asserted kernel, and Cartan's Theorem B gives the last assertion.
\end{proof}

\begin{example}[the cusp]
\label{261212.150022.911}
Consider the cuspidal curve $\X = \set{y^2 = x^3} \subset \CC^2$ and its normalisation
\begin{eqn}
	\nu : \CC \too \X
\qqtext{given by}
	t \mapstoo (t^2, t^3)
\fullstop
\end{eqn}
Since $\nu$ is a homeomorphism, $\X$ is contractible and $\rm{H}_1 (\X)$ is simply the pair groupoid $\X \times \X$.
It is a complex analytic groupoid whose space of arrows is singular along $\set{0} \times \X$ and $\X \times \set{0}$.
The continuous primitive $F = \nu^{-1}$ defines the continuous additive function
\begin{eqn}
	Z : \X \times \X \too \CC
\qtext{given by}
	Z \big( \nu(t_1), \nu(t_2) \big) \coleq t_2 - t_1
\fullstop
\end{eqn}
It is holomorphic whenever both endpoints lie in the smooth locus of $\X$.
However, if $Z$ were holomorphic everywhere, then fixing the first endpoint at the cusp would give a holomorphic germ at the cusp whose pullback by $\nu$ is $t$.
This is impossible since $t \notin \CC\{t^2, t^3\}$.

On the other hand, consider the Kähler differential $\omega \coleq 2x \d{y} - 3y \d{x}$ on $\X$.
We have
\begin{eqn}
	\nu^\ast \omega = 2t^2 \d{(t^3)} - 3t^3 \d{(t^2)} = 0
\fullstop
\end{eqn}
Nevertheless, the germ of $\omega$ at the cusp is nonzero.
Indeed, the relations between $\d{x}$ and $\d{y}$ are generated by $-3x^2 \d{x} + 2y \d{y}$, and $y$ is not a multiple of $x^2$ in the local ring $\CC\{t^2, t^3\}$.
Thus, even knowing all the integrals along paths in the smooth locus would not suffice to recover an arbitrary Kähler differential on $\X$.
\end{example}

\subsection{Separation of Points by Integrals}
\label{261217.001001.002}

By \autoref{261217.112001.001}, global holomorphic functions separate the arrows of the first homology groupoid of a Stein space.
Integrals of closed holomorphic one-forms vanish on all identity arrows.

\enlargethispage{2\baselineskip}

\begin{theorem}[separation by integrals]
\label{261217.112001.002}
Let $\X$ be a Stein manifold and let $[c_1]$, $[c_2]$ be any two arrows of $\rm{H}_1 (\X)$.
There exists a closed holomorphic one-form $\omega$ on $\X$ such that 
\begin{eqn}
	Z_\omega([c_1]) \neq Z_\omega([c_2])
\end{eqn}
if and only if no positive integral multiple of $c_2-c_1$ is a boundary.
For arrows with the same endpoints, this means precisely that $[c_2-c_1]$ has infinite order in $\H_1 (\X; \ZZ)$.
\end{theorem}

\begin{proof}
Put $c = c_2-c_1$.
If $\del c \neq 0$, choose a holomorphic function $f$ equal to $1$ at one point of the support of $\del c$ and $0$ at the others.
A product of suitably normalised functions separating pairs of points suffices.
Then $\int_c \d{f}$ is the nonzero coefficient of that point, and no positive integral multiple of $c$ is a boundary.

If $\del c = 0$, then 
\begin{eqn}
	Z_\omega([c_2]) - Z_\omega([c_1]) = \op{Per}\omega([c])
\fullstop
\end{eqn}
By \autoref{261212.150022.871}, every homomorphism $\H_1 (\X; \ZZ) \to \CC$ occurs as a period homomorphism.
All such homomorphisms vanish on torsion.
If $[c]$ has infinite order, its image in $\H_1 (\X; \ZZ) \otimes_\ZZ \QQ$ is nonzero, so a $\QQ$-linear functional on this space detects it.
\end{proof}

Recall that the same cycle may be regarded as an isotropy arrow at any point of $\X$, and that its integral is independent of this choice.
If $\H_1 (\X; \ZZ)$ is torsion-free, the only distinct arrows that the integrals fail to distinguish are precisely the arrows $h_x$ and $h_y$ corresponding to the same class $h$ at different points.
Indeed, by \autoref{261217.112001.002}, their underlying chains must differ by a boundary, and a nonzero boundary of a $1$-chain determines both endpoints.
We can distinguish $h_x$ from $h_y$ by pulling back a holomorphic function separating $x$ and $y$ along either $s$ or $t$.
More generally, the pullbacks by $s$ and $t$ distinguish any two arrows with different sources or different targets.
For arrows with the same endpoints, all these pullbacks take the same value.
It is precisely here that torsion in the first homology group enters the separation problem.

In fact, it suffices to include the pullbacks by just one of the two maps $s$ and $t$.
Indeed, for any holomorphic function $f$ on $\X$, the difference $f \circ t - f \circ s$ is itself an integral.

\begin{corollary}[separation on Stein spaces]
\label{261217.170001.001}
Let $\X$ be a reduced Stein space.
\begin{enumerate}
\item
Two arrows $[c_1]$, $[c_2]$ of $\rm{H}_1 (\X)$ can be distinguished by the integral of a global section of $\cal{O}_\X / \underline{\CC}$ if and only if no positive integral multiple of $c_2-c_1$ is a boundary.

\item
These integrals separate the points of every source fibre if and only if $\H_1 (\X; \ZZ)$ is torsion-free.
The same holds for target fibres.

\item
Together with the pullbacks of holomorphic functions on $\X$ by $s$ alone, these integrals separate all the arrows of $\rm{H}_1 (\X)$ if and only if $\H_1 (\X; \ZZ)$ is torsion-free.
The same holds with $t$ in place of $s$.
\end{enumerate}

In particular, on any open Riemann surface $\X$, the integrals of holomorphic one-forms separate the points of the universal abelian cover of $\X$.
\end{corollary}

\begin{proof}
The proof of \autoref{261217.112001.002} applies verbatim, using \autoref{261212.150022.910} to prescribe the periods.

Two arrows with the same source and different targets can be distinguished by an integral of the form $f \circ t - f \circ s$, since $\X$ is Stein.
For arrows with the same endpoints, the first assertion gives the desired separation whenever $\H_1 (\X; \ZZ)$ is torsion-free.
Conversely, if $h$ is a nonzero torsion class, then $h_x$ and $1_x$ are distinct arrows in the same source fibre which agree under every integral.
The argument for target fibres is identical.

The third assertion follows immediately from the second, since the pullbacks by $s$ distinguish arrows with different sources, and likewise for $t$.

Finally, by the Behnke--Stein Theorem, every open Riemann surface is Stein.
By the Stein Embedding Theorem and \cite[Theorem~7.2]{Milnor1963}, it therefore has the homotopy type of a graph.
In particular, its first homology group is free abelian.
The final assertion now follows from the second assertion and \autoref{261212.150022.825}.
\end{proof}

\begin{example}[the real projective plane]
\label{261217.131501.003}
Let $\X = \RR\PP^2$.
Since $\H_1 (\X; \ZZ) \cong \ZZ/2$, there are precisely two arrows between any two points of $\X$.
Every complex-valued closed one-form has zero periods, so its integral takes the same value on these two arrows.

We can distinguish them explicitly using the antipodal covering $\SS^2 \to \RR\PP^2$.
By \eqref{261212.150022.827}, an arrow is a pair $(u,v)$ of unit vectors in $\RR^3$ up to simultaneous change of sign.
The two arrows with the same endpoints are given by $(u,v)$ and $(u,-v)$.
The nine functions $u_i v_j$, for $1 \leq i,j \leq 3$, descend to $\rm{H}_1 (\X)$ and distinguish these two arrows, since at least one of the products is nonzero.
\end{example}

\begin{example}[the complex projective linear group]
\label{261217.131501.004}
Let $\X = \op{PGL}_2 (\CC)$.
This is the complement of the determinant quadric in $\CC\PP^3$, hence is affine and Stein.
The double cover $q : \op{SL}_2 (\CC) \to \X$ is universal, since polar decomposition gives a deformation retraction of $\op{SL}_2 (\CC)$ onto $\op{SU}(2) \cong \SS^3$.
Thus $\H_1 (\X; \ZZ) \cong \ZZ/2$.

As in \autoref{261217.131501.003}, an arrow is a pair $(A,B)$ of points of the universal cover up to simultaneous change of sign.
In this case the group structure gives a biholomorphism
\begin{eqn}
    \rm{H}_1 (\X) \iso \X \times \op{SL}_2 (\CC)
\qtext{sending}
    [A,B] \mapstoo (q(A), A^{-1} B)
\fullstop
\end{eqn}
Indeed, the inverse sends $(x,M)$ to $[A,AM]$ for either lift $A$ of $x$.
In these coordinates the source and target are $x$ and $x q(M)$, respectively.
Thus the two arrows with prescribed endpoints are $(x,M)$ and $(x,-M)$.
The matrix entries of $M$ distinguish them, whereas the integral of every closed holomorphic one-form takes the same value on both.
\end{example}


\phantomsection
\addcontentsline{toc}{section}{References}
\bibliographystyle{src/declare-bibliography}
\bibliography{src/bibliography}

\end{document}